%% file: tipping-point-for-energy-system-design.tex
\documentclass[reqno]{amsart}

\input{setup}
\input{commands}

\title[Tipping Points in Energy System Design]{%
  Computing Tipping Points in Energy System Design\\
    via Bilevel Optimization}

\author[J. Alker, H. Lefebvre, M. Pfetsch, M. Schmidt]{%
    Jonas Alker \orcidlink{0009-0007-8242-7540},
    Henri Lefebvre \orcidlink{0009-0004-2914-9850},\\
    Marc E. Pfetsch \orcidlink{0000-0002-0947-7193},
    Martin Schmidt \orcidlink{0000-0001-6208-5677}}

\address[J. Alker]{%
    TU Darmstadt,
    Department of Mathematics,
    Germany}
\email{alker@mathematik.tu-darmstadt.de}

\address[H. Lefebvre]{LIRMM, University of Montpellier, CNRS,
  Montpellier, France}
\email{henri.lefebvre@cnrs.fr}

\address[M. E. Pfetsch]{%
    TU Darmstadt,
    Department of Mathematics,
    Germany}
\email{pfetsch@mathematik.tu-darmstadt.de}

\address[M. Schmidt]{%
  Trier University,
  Department of Mathematics,
  Universitätsring 15,
  54296 Trier,
  Germany}
\email{martin.schmidt@uni-trier.de}

\begin{document}

\begin{abstract}
  \input{abstract}
\end{abstract}

\keywords{\input{keywords}}
\subjclass[2020]{\input{msc2020}}

\maketitle

\input{introduction}
\input{slr}
\input{special-cases}
\input{variable-bounds}
\input{generalized-flow-energy-modeling}
\input{comp-study}
\input{conclusion}

\section*{Acknowledgement}

\noindent
This article was supported by the German BMFTR in the context
of the RODES project (grant number 05M22RDA).
We gratefully acknowledge the contribution of Paul Stursberg
from Siemens AG, who provided access to the Power-to-Heat model
used in our computational experiments.

\section*{Use of AI}

\noindent
The authors used OpenAI Codex and Anthropic Claude to assist with language editing,
checking mathematical consistency, verifying bibliographic
information, and basic coding tasks. The authors reviewed the resulting material
and take full responsibility for the final manuscript.

\printbibliography

\appendix
\markboth{\MakeUppercase{\shortauthors}}{\MakeUppercase{\shorttitle}}
\input{comp_results_backup}

\end{document}

%% file: setup.tex
\usepackage[T1]{fontenc}
\usepackage[main=english]{babel}
\usepackage[autostyle]{csquotes}
\usepackage[backend=biber, style=authoryear-comp, maxbibnames=99, maxcitenames=2, giveninits=true, uniquename=init]{biblatex}
\usepackage{xspace}
\usepackage{xifthen}
\usepackage{amsthm}
\usepackage{tabularx}
\usepackage{booktabs}
\usepackage{microtype}
\usepackage{todonotes}
\usepackage{tikz}
\usepackage{enumitem}
\usepackage{mathtools}
\usepackage[hypertexnames=false,breaklinks,colorlinks=true,citecolor=blue,linkcolor=blue,urlcolor=blue!50!black]{hyperref}
\usepackage{pgf}
\usepackage{pgfplots}
\usepackage{pgfplotstable}
\pgfplotsset{compat=1.15}
\usepackage{rotating}
\usepackage{dsfont}
\usepackage{orcidlink}

\usetikzlibrary{shapes.geometric, arrows.meta, bending, positioning, calc}

\usepackage{siunitx}
\usepackage{eurosym}

\usepackage[textfont=it,font=small,margin=0pt]{caption}
\usepackage{subcaption}
\makeatletter
\patchcmd{\@settitle}{\uppercasenonmath\@title}{\bfseries\scshape\large}{}{}
\patchcmd{\@setauthors}{\MakeUppercase}{\scshape\normalsize}{}{}
\makeatother

\vfuzz \hfuzz
\newcommand{\timelimit}{7200}

\pgfplotstableread[col sep=space]
{performance_times_allcost.dat}\allcosttable

\pgfplotstableread[col sep=space]
{performance_times_alldesign.dat}\alldesigntable

\pgfplotstableread[col sep=space]
{performance_times_allcost_orig.dat}\allcostorigtable

\pgfplotstableread[col sep=space]
{performance_times_alldesign_orig.dat}\alldesignorigtable

\pgfplotstablegetrowsof{\allcosttable}
\pgfmathtruncatemacro{\totalinstances}{\pgfplotsretval}

\pgfplotscreateplotcyclelist{mycolors}{
    {blue!90!black, very thick},
    {orange!80!black, very thick},
    {green!50!black, very thick},
    {violet!90!black, very thick}
}

\newcommand{\addcumulativeplot}[3]{%

    \pgfplotstablesort[
    sort key=#1,
    sort cmp={float <}
    ]{\sortedtable}{#3}

    \def\coordinates{(0,0)}
    \newcount\solvedcount
    \newcount\rowindex

    \solvedcount=0
    \rowindex=0

    \loop
    \ifnum\rowindex<\totalinstances

    \pgfplotstablegetelem{\the\rowindex}{#1}\of\sortedtable
    \edef\currenttime{\pgfplotsretval}

    \pgfmathparse{\currenttime < \timelimit}

    \ifnum\pgfmathresult=1
    \advance\solvedcount by 1

    \pgfmathparse{\the\solvedcount/\totalinstances}

    \xdef\coordinates{%
        \coordinates
        (\currenttime,\pgfmathresult)
    }
    \fi

    \advance\rowindex by 1

    \repeat

    \pgfmathparse{\the\solvedcount/\totalinstances}

    \xdef\coordinates{%
        \coordinates
        (\timelimit,\pgfmathresult)
    }

    \addplot+[const plot, no marks]
    coordinates {\coordinates};

    \addlegendentry{#2}
}


%% file: commands.tex
\newcommand{\R}{\mathds{R}}

\newcommand{\card}[1]{\lvert #1 \rvert}
\newcommand{\abs}[1]{\lvert #1 \rvert}
\newcommand{\norm}[1]{\left\lVert #1 \right\rVert}
\newcommand{\define}{\coloneqq}

\newcommand{\Defset}[3][\defsep]{\Set{#2#1#3}}
\newcommand{\set}[1]{\{#1\}}
\newcommand{\Set}[1]{\left\{#1\right\}}

\DeclareMathOperator*{\argmin}{argmin}

\DeclareMathOperator{\supp}{supp}

\newtheorem{lemma}{Lemma}
\newtheorem{assumption}{Assumption}
\newtheorem{corollary}{Corollary}
\newtheorem{proposition}{Proposition}
\newtheorem{theorem}{Theorem}
\newtheorem{claim}{Claim}


%% file: abstract.tex
Changes in operational and investment costs can alter the
optimal technology mix of an energy system. We study tipping points,
which are defined as the smallest cost perturbations for which at least one
optimal design satisfies some prescribed requirements. We formulate this
problem as an optimistic bilevel optimization problem with a linear
follower and a set of desired follower solutions. We establish existence
of solutions under
weak assumptions and identify a tractable special case related to
inverse optimization. For generalized minimum-cost flow models with
shared capacity variables, we derive variable bounds and cycle
constraints from follower optimality and the network structure. We
compare single-level reformulations based on complementarity, strong
duality, and the follower's value function. A power-to-heat case study
illustrates the minimum investment-cost changes needed for an optimal
design without a gas boiler. Finally, numerical experiments on randomly generated
networks show that the relative performance of the reformulations
depends strongly on whether only investment costs or both operational
and investment costs may change.


%% file: keywords.tex
Linear programming, bilevel optimization, generalized network flows,
bound tightening, energy system design.%

%% file: msc2020.tex
Primary 90C26; Secondary 90C05, 90C31, 90C35.%

%% file: introduction.tex
\section{Introduction}

\noindent
In this paper we consider a special bilevel problem, the
\emph{tipping point} problem, which can be described as follows:
Let $A\in\R^{m\times n}$, $b\in\R^m$, and let
$S(c)$ be the set of optimal solutions of the
linear optimization problem
\begin{equation} \label{opt:lp} \tag{LP}
  \begin{aligned}
    \min_{x} \quad & c^\top x \\
    \text{s.t.} \quad & A x = b,\\
    & x \ge 0,
  \end{aligned}
\end{equation}
which we consider to be parameterized by the objective function
coefficients~$c$.
Let~$\tilde{c} \in \R_+^n$ be a nominal objective vector and~$D
\subseteq \R_+^n$ be a set of \emph{desired solutions}.
Define $C \subseteq \R_{+}^n$ as the set of feasible objective
vectors and assume that $\tilde{c}\in C$.

The goal of the tipping point problem is to find the smallest modification of the objective
function such that an optimal solution of \eqref{opt:lp} with the
modified objective function is desired, i.e., we want to solve the
tipping point problem, defined as
\begin{equation} \label{opt:bilevel} \tag{TP}
  \begin{aligned}
    \min_{c, x} \quad & \norm{c - \tilde{c}}_p \\
    \text{s.t.} \quad & x \in D \cap S(c), \\
    & c \in C
  \end{aligned}
\end{equation}
using some $p$-norm $\norm{\cdot}_p$ with $p \in [1, \infty]$ to measure the deviation of the objective vector.
The problem~\eqref{opt:bilevel} is an optimistic bilevel
problem in the sense that not all, but at least one optimal solution of
the follower problem has to satisfy~$x \in D$.
It is a special case (only modify
costs) of bilevel problems, which have been studied to analyze counterfactual
explanation problems~\parencite{Kurtz2026, Engelhardt2025} and a generalization of inverse optimization~\parencite{Ahuja2001, Yang1997}.

Several interesting questions in the context of sensitivities of the nominal problem~\eqref{opt:lp} can be formalized within the bilevel problem~\eqref{opt:bilevel}.
These include the robustness of a desired nominal solution against uncertainties in the objective, where~$D$ can be interpreted as a set of solutions that shall be avoided, or optimal decisions from a price maker's perspective, such that a rationally acting follower can choose a desired solution.
In this paper, we consider a \emph{generalized minimum cost flow} problem as a special case of~\eqref{opt:lp} motivated by energy planning models.
Here, the leader variables~$c$ correspond to operational and investment costs of several energy conversion processes.
In this context, the model~\eqref{opt:bilevel} can be used, for example, to determine the minimal innovation gap required for a climate-neutral energy supply to become cost-optimal.

\subsection{Related Literature}

Energy system models such as PyPSA~\parencite{PYPSA},
CESM~\parencite{CESM}, and PERSEUS-gECT~\parencite{PERSEUS-gECT} combine
investment and operational decisions across technologies and energy
carriers. In this context, generalized flows provide a natural
model of conversion efficiencies. Early treatments of these
generalized flows are due to \textcite{Jewell1962,Dantzig1963},
whereas \textcite{Goldberg1988} develop polynomial-time combinatorial
algorithms for the generalized circulation problem.

Our problem is closely related to inverse optimization, which
perturbs problem data to make a prescribed solution optimal.
\textcite{Zhang1996} study inverse linear optimization, including
minimum-cost flows; \textcite{Yang1997} consider inverse maximum-flow
and minimum-cut problems, and \textcite{Zhang1998} treat inverse
minimum cuts. \textcite{Ahuja2002} give combinatorial algorithms for
inverse network-flow problems and, very recently, \textcite{Ley2026}
study integral cost modifications.

The hierarchical structure is captured by bilevel optimization;
see \textcite{Dempe2002}. Counterfactual explanations extend the
inverse perspective to desired properties of optimal solutions.
\textcite{Kurtz2026} study strong, weak, and relative explanations
for linear optimization, while \textcite{Engelhardt2025} consider
integer optimization. \textcite{Lefebvre2026} formulate weak
explanations as bilevel problems and develop a tailored penalty
alternating direction method.

Bound tightening is also central to network optimization.
\textcite{Moulin2010} derive path-based big-$M$ coefficients for
transmission expansion with re-design. For optimal transmission
switching, \textcite{Pineda2024} tighten big-$M$ values using an upper
bound on generation costs, while \textcite{Pineda2026} retain selected
binary switching decisions in optimization-based bounding problems.
These studies motivate using both objective information and network
structure to strengthen our single-level reformulations.

\subsection{Contributions and Structure of the Paper}
We study minimal changes in operational and investment costs
  that make an energy system design with desired properties optimal.
  We establish existence under weak assumptions, identify a tractable
  special case, and derive variable bounds and cycle constraints from
  follower optimality and the generalized-flow structure. Finally, we
  compare standard single-level reformulations on a power-to-heat case
  study and on randomly generated networks.

This paper is structured as follows:
In Section~\ref{sec:problem} we analyze the tipping point problem
\eqref{opt:bilevel} and state three well-known single-level
reformulations.
Additionally, the relation to similar formulations from the literature
is explained and some special cases are discussed.
Since the computational performance of bilevel problems correlates with the quality of the
variable bounds, we develop some general variable bounds in Section~\ref{sec:varbounds}.
In Section~\ref{sec:genflow} we consider a special case of~\eqref{opt:bilevel}, where the follower problem is given by a generalized min-cost flow problem.
After formulating the single-level problems for this instance, we derive additional bounds and constraints using the combinatorial structure of the follower problem.
We evaluate the method by presenting a case study for an energy model from practice
and evaluating the computational capabilities of the different single-level reformulations on randomly generated instances in Section~\ref{sec:computation}.
We end with a conclusion in Section~\ref{sec:conclusion}.


%% file: slr.tex
\section{Tipping Points}
\label{sec:problem}

\noindent
We show that under mild assumptions, Problem~\eqref{opt:bilevel} has an optimal
solution. To this end, let us make the following standing assumption.

\begin{assumption}
  \label{ass:standing-assumption}
  The set~$P\define\Defset{x\in\R^n_+}{Ax=b}$ is nonempty,
  and $C$ is closed.
\end{assumption}

\begin{theorem} \label{thm:existence}
  Suppose that Assumption~\ref{ass:standing-assumption} holds.
  Then, Problem~\eqref{opt:bilevel} is either infeasible or has a
  solution.
\end{theorem}

\begin{proof}
  Suppose that~\eqref{opt:bilevel} is feasible.
  The polyhedron $P$ has finitely many nonempty faces~$\mathcal{F}$.
  For each such face $F \in \mathcal{F}$, let
  $K_F\define\Defset{c\in\R^n_+}{F\subseteq S(c)}$.
  Each $K_F$ is closed, being the intersection of the halfspaces
  $c^\top(y-x)\ge0$ for $x\in F$ and $y\in P$ with $\R^n_+$.
  Since every nonempty optimal set $S(c)$ is a face of $P$, the set
  of feasible leader decisions is exactly
  \[
    C\cap\bigcup_{F \in \mathcal{F}: F\cap
      D\ne\emptyset} K_F.
  \]
  This set is nonempty and closed. The continuous and coercive objective
  $c\mapsto\norm{c-\tilde{c}}_p$ therefore attains its minimum at
  some $c^\star$. Choosing $x^\star\in D\cap S(c^\star)$ gives
  an optimal solution of~\eqref{opt:bilevel}.
\end{proof}

\subsection{Single-Level Reformulations}
\label{sec:slr}

To solve the bilevel problem~\eqref{opt:bilevel}, we reformulate the
problem as a single-level problem.
We remark that the following ideas are standard for bilevel programs \parencite[see, e.g.,][]{Dempe2002}.
Here, we state three different single-level
reformulations of \eqref{opt:bilevel}.
All of them are based on formulating the condition $x \in S(c)$ as
explicit constraints.

One option is to use the KKT conditions of the lower-level problem to
state \eqref{opt:bilevel} as the single-level problem with
complementarity constraints:
\begin{equation}
  \label{opt:bilevel:KKT}
  \tag{TP-KKT}
  \begin{aligned}
    \min_{c, x, \pi} \quad & \norm{c - \tilde{c}}_p \\
    \text{s.t.} \quad & x \in D, \, c \in C, \\
    & A x = b, \, x \ge 0, \, A^\top \pi \le c, \\
    & x^\top \big(c - A^\top \pi\big) = 0.
  \end{aligned}
\end{equation}
Here, $\pi \in \R^m$ are the lower-level dual variables.
If $C$ and $D$ are polyhedral and $p\in\{1,\infty\}$,
linearizing the norm yields a linear optimization problem with
complementarity constraints (LPCC).
There are several well-known techniques to handle the complementarity
constraints \parencite[see, e.g.,][]{Balas1998, Fischer2018, Fischer2020}.
One may also treat the products $x_i (A^\top \pi)_i$ as nonlinear
terms, leading to nonlinear and nonconvex constraints.
Another well-known approach is reformulating the complementarity $x_i
(c - A^\top \pi)_i = 0$ with linear constraints using additional
binary variables.
To this end, let $M$ be an upper bound both on $x_i$ and $(c - A^\top \pi)_i$.
Then, the complementarity constraint is equivalent to $x_i \le M z_i$,
$(c - A^\top \pi)_i \le M (1 - z_i)$, and $z_i \in \{0,1\}$.
The advantage of the resulting MIP reformulation is the possibility of using
standard MIP-solvers.
However, it is known that large $M$ values may cause numerical
trouble and weak relaxations.

Alternatively, strong duality in linear optimization can be used to obtain
the following single-level formulation:
\begin{equation} \label{opt:bilevel:SD} \tag{TP-SD}
    \begin{aligned}
        \min_{c, x, \pi} \quad & \norm{c - \tilde{c}}_p \\
        \text{s.t.} \quad & x \in D, \, c \in C, \\
        & A x = b, \, x \ge 0, \, A^\top \pi \le c, \\
        & c^\top x \le b^\top \pi.
    \end{aligned}
\end{equation}
Note that the strong-duality constraint $c^\top x \le b^\top \pi$ is
indeed nonlinear and nonconvex, since $c$ and $x$ are both variables
in this problem.

Lastly, we recall the value-function formulation given as
\begin{equation}
  \label{opt:bilevel:value}
  \tag{TP-$\varphi$}
  \begin{aligned}
    \min_{c, x, \nu} \quad & \norm{c - \tilde{c}}_p \\
    \text{s.t.} \quad & x \in D, \, c \in C, \\
    & A x = b, \, x \ge 0, \\
    & c^\top x = \nu, \, \nu \le \varphi(c),
  \end{aligned}
\end{equation}
where $\varphi(c)$ describes the optimal value of \eqref{opt:lp}
with objective coefficients $c$.
In comparison to the other single-level reformulations, the
value-function reformulation has fewer variables, since it does not
explicitly include dual variables.
One downside of the formulation~\eqref{opt:bilevel:value} is that
in addition to the nonlinear constraint $c^\top x = \nu$, a nonsmooth
constraint $\nu \le \varphi(c)$ is present.
However, the constraint $\nu - \varphi(c) \le 0$ is convex and
optimal solutions of \eqref{opt:lp} parameterized by $c$ provide
supergradients for $\varphi$ at $c$.
Indeed, $\varphi$ is the infimum of affine functions of $c$,
and $x\in S(c)$ implies
$\varphi(c')\le\varphi(c)+x^\top(c'-c)$.


%% file: special-cases.tex
\subsection{Special Cases}

Due to its bilevel structure, Problem \eqref{opt:bilevel} is
nonconvex in general and very challenging to solve.
In some special cases of $D$ and $C$,
the problem reduces to well-studied problems.
We discuss some of these cases in the following.

The problem is trivial if an optimal solution of the nominal problem
exists that is desired, i.e., contained in $D$.
Recall that the nominal problem is given by \eqref{opt:lp}
parameterized with the nominal costs $\tilde{c}$.
Since $\tilde{c} \in C$ by assumption, no modifications to the costs
are necessary in this case.

\begin{proposition}[No Modifications]
  Let $\tilde{x} \in D \cap S(\tilde{c})$.
  Then, $(\tilde{c}, \tilde{x})$ is optimal for~\eqref{opt:bilevel}
  with optimal objective function value $0$.
\end{proposition}

We can observe that \eqref{opt:bilevel} generalizes the problem of
inverse optimization.
In particular, if $D = \{\hat{x}\}$ with $\hat{x} \in P$, the problem
simplifies to
\begin{equation}
  \label{opt:inverse}
  \tag{IO}
  \begin{aligned}
    \min_{c}\quad &\norm{c - \tilde{c}}_p \\
    \text{s.t.} \quad &\hat{x} \in S(c), \, c \in C.
  \end{aligned}
\end{equation}
The condition $\hat{x} \in S(c)$ can be formulated using
linear constraints in $c$.
This can be seen by fixing $x$ to $\hat{x}$ in the
formulation~\eqref{opt:bilevel:SD} so that all nonlinearities vanish \parencite[see also][]{Ahuja2001, Zhang1996}.

\begin{proposition}[Inverse Optimization]
  If $D = \{\hat{x}\}$ with $\hat{x} \in P$ holds, i.e., $\card{D} =
  1$, and $C$ is convex, Problem \eqref{opt:bilevel} is convex.
  If $C$ is polyhedral, then for $p=1$ or $p=\infty$ it can
  be written as a linear optimization problem. For $p=2$, we obtain
  a convex quadratic optimization problem after squaring the norm.
\end{proposition}

Another interesting and tractable case is the following.
Let $I$, $J \subseteq [n] \define \set{1, \ldots, n}$ and let $D$ and
$C$ be defined as
\begin{subequations}
    \label{eq:samesetI}
    \begin{align}
    D &\define \Defset{x \in \R^n_+}{x_I = 0}, \label{eq:samesetI:F} \\
    C &\define \Defset{c \in \R^n_+}{c_J = \tilde{c}_J}, \label{eq:samesetI:L}
    \end{align}
\end{subequations}
such that the leader prohibits the usage of variables $x_I$, while being limited to only controlling variables $c_{[n] \setminus J}$.
Under certain assumptions on $I$ and $J$, cf.\ Theorem~\ref{thm:samesetI}, solving the follower and leader problems separately can yield optimal solutions.

\begin{theorem} \label{thm:samesetI}
  Suppose that Assumption~\ref{ass:standing-assumption} holds.
  Let~$D$ and~$C$ be defined as in \eqref{eq:samesetI}
  with $I \cup J = [n]$.
  If there exist $\gamma$ and $\chi$ satisfying
  \begin{subequations}
      \label{def:follower}
      \begin{align}
          \chi &\in \argmin_x \Defset{\tilde{c}^\top x}{x \in P \cap D}, \label{def:xF}\\
          \gamma &\in \argmin_c \Defset{\norm{c - \tilde{c}}_p}{c \in C,\; \chi \in S(c)}, \label{def:cF}
      \end{align}
  \end{subequations}
  then $(\gamma, \chi)$ is optimal for~\eqref{opt:bilevel}.
\end{theorem}

\begin{proof}
  We can directly see that $(\gamma,\chi)$ is feasible for~\eqref{opt:bilevel}.
  By \eqref{def:xF} we get $\chi \in D$, $A\chi = b$, and $\chi \ge 0$;
  by \eqref{def:cF} we obtain $\gamma \in C$ and $\chi \in S(\gamma)$.
  The feasibility of \eqref{opt:bilevel} implies the existence of an
  optimal solution $(c^{\star}, x^{\star})$ of \eqref{opt:bilevel},
  see Theorem~\ref{thm:existence}.
  Assume $\chi \notin S(c^{\star})$, i.e., $(c^{\star})^\top
  x^{\star} < (c^{\star})^\top \chi$ since $\chi$ is feasible for the
  follower's problem but not optimal.
  Let $H \define [n] \setminus I$ and note that $H \subseteq J$.
  Since $x^\star \in P \cap D$, this leads to
  \begin{equation*}
      (c^{\star})^\top \chi
      \overset{\eqref{eq:samesetI:F}}{=} (c^{\star}_H)^\top \chi_H
      \overset{\eqref{eq:samesetI:L}}{=} \tilde{c}_H^\top \chi_H
      \overset{\eqref{def:xF}}{\le} \tilde{c}_H^\top x^{\star}_H
      \overset{\eqref{eq:samesetI:L}}{=} (c^{\star}_H)^\top x^{\star}_H
      \overset{\eqref{eq:samesetI:F}}{=} (c^{\star})^\top x^{\star},
  \end{equation*}
  contradicting $(c^\star)^\top x^\star < (c^\star)^\top \chi$.
  Hence, $\chi \in S(c^{\star})$.
  Then, $c^{\star}$ is feasible for the problem in~\eqref{def:cF} and
  we have $\norm{\gamma - \tilde{c}}_p \le \norm{c^{\star} - \tilde{c}}_p$,
  since $\gamma$ minimizes $\norm{c - \tilde{c}}_p$ among all $c \in C$
  with $\chi \in S(c)$.
  Therefore, $(\gamma, \chi)$ is optimal for~\eqref{opt:bilevel}.
\end{proof}

The above theorem shows that under certain assumptions, the
problem~\eqref{opt:bilevel} can be solved optimally by solving two
convex optimization problems, namely~\eqref{def:xF} and~\eqref{def:cF}.
For $p=1$ or $p=\infty$, both can be written as linear
optimization problems; for $p=2$, the second becomes a convex
quadratic optimization problem after squaring the norm.
The pair~$(\gamma, \chi)$ is feasible for \eqref{opt:bilevel} even without
the assumptions and can be used as a primal heuristic.
Note that the feasibility of the problem~\eqref{def:cF} is not clear
for arbitrary $\chi$.


%% file: variable-bounds.tex
\section{Variable Bounds}
\label{sec:varbounds}

\noindent
When solving the reformulation~\eqref{opt:bilevel:KKT}, the bilinear
terms may be linearized by introducing a binary variable and a big-$M$
constraint.
This procedure is only applicable if finite variable bounds are
available.
Moreover, the LP relaxation of any of the above single-level
reformulations benefits from smaller variable bounds.
Note that MIP-solvers like \textsf{SCIP} already implement several
of these techniques \parencite{Achterberg2007, Savelsbergh1994}.
These techniques include the bound propagation of linear constraints or
\emph{optimization-based bound tightening} (OBBT).
In \textcite{Moulin2010, Pineda2024}, OBBT procedures for DC power flow
models are presented.
An improved version for topology optimization on DC power flow models
is proposed by \textcite{Pineda2026}.
In this section, we collect some additional bound propagation techniques.


Suppose $(\hat{c}, \hat{x})$ is a feasible solution
for~\eqref{opt:bilevel}.
The objective value $\norm{\hat{c} - \tilde{c}}_p$ can be used to bound
the entries of the leader variables as follows.

\begin{lemma}[Leader Variable Bounds] \label{lem:bounds:leader}
  Let $(\hat{c}, \hat{x})$ be a feasible solution
  of~\eqref{opt:bilevel} with
  $\nu = \norm{\tilde{c} - \hat{c}}_p$.
  Then, every optimal solution $(c^{\star}, x^{\star})$ of
  \eqref{opt:bilevel} satisfies
  \[
    \tilde{c}_i - \nu
    \le c^{\star}_i \le \tilde{c}_i + \nu
    \quad \forall i \in [n].
  \]
\end{lemma}

\begin{proof}
  For $p < \infty$ we have
  \begin{equation*}
    \sum_{i \in [n]} \abs{c^{\star}_i - \tilde{c}_i}^p
    = \norm{c^{\star} - \tilde{c}}_p^p \le \norm{\hat{c} - \tilde{c}}_p^p = \nu^p.
  \end{equation*}
  For $p = \infty$ we have:
  \begin{equation*}
    \max_{i \in [n]} \; \abs{c^{\star}_i - \tilde{c}_i}
    = \norm{c^{\star} - \tilde{c}}_p \le \norm{\hat{c} - \tilde{c}}_p = \nu.
  \end{equation*}
  Thus, in both cases we obtain for all entries: $\abs{c^{\star}_i - \tilde{c}_i} \leq
  \nu$.
\end{proof}
The above lemma allows us to tighten the leader variable bounds whenever an
improving feasible solution for \eqref{opt:bilevel} is found.
This motivates using~\eqref{def:follower} as a primal heuristic or employing other primal heuristics for bilevel programs \parencite[see, e.g.,][]{Lefebvre2026}.

Using nonnegativity of $c$ and $x$, we can obtain bounds for all follower
variables based on feasible and optimal solutions of the follower problem.
Here and in the following, we assume without loss of generality that all
lower bounds are nonnegative due to the constraints
$c \in C \subseteq \R^n_+$ and $x \in D \subseteq \R^n_+$.

\begin{lemma}[Follower Variable Bounds]
  \label{lem:bounds:follower}
  Let $[\underline{c}, \bar{c}]$ and $[\underline{x}, \bar{x}]$ be
  valid variable bounds on $c$ and~$x$ for all optimal solutions
  of~\eqref{opt:bilevel}.
  Moreover, let $\hat{x}$ be feasible for \eqref{opt:lp} and
  $(c^{\star}, x^{\star})$ be an optimal solution of
  \eqref{opt:bilevel}.
  \begin{enumerate}[label=(\alph*)]
  \item\label{lem:ub:follower} The following holds:
    \begin{equation*}
      \underline{c}_i x^{\star}_i
      \le \bar{c}^\top \hat{x} - \sum_{j \neq i} \underline{c}_j
      \underline{x}_j
      \quad\forall i \in [n].
    \end{equation*}
  \item\label{lem:lb:follower}
    If $\hat{x}$ is optimal for~\eqref{opt:lp} with objective $\underline{c}$, then
    \begin{equation*}
      \bar{c}_i x^{\star}_i \ge \underline{c}^\top \hat{x} - \sum_{j \neq
        i} \bar{c}_j \bar{x}_j \quad\forall i \in [n].
    \end{equation*}
  \end{enumerate}
\end{lemma}

\begin{proof}
  Since $(c^{\star},x^{\star})$ is feasible for \eqref{opt:bilevel},
  $x^{\star}$ is optimal for~\eqref{opt:lp} with objective $c^{\star}$.
  Since $\hat{x}$ is feasible for the same problem, we have
  $(c^{\star})^\top x^{\star} \le (c^{\star})^\top \hat{x}$.
  Additionally, we have $0 \leq \underline{c} \leq c^{\star} \le
  \bar{c}$ and $0 \leq \underline{x} \leq x^{\star}$.
  We obtain
  \begin{equation*}
    \underline{c}_i x^{\star}_i + \sum_{j \neq i} \underline{c}_j \underline{x}_j
    \le (c^{\star})^\top x^{\star}
    \le (c^{\star})^\top \hat{x}
    \le \bar{c}^\top \hat{x},
  \end{equation*}
  which shows~\ref{lem:ub:follower}.

  To show~\ref{lem:lb:follower}, recall that $x^{\star}$ is feasible
  for \eqref{opt:lp}.  By assumption, $\hat{x}$ is optimal for
  \eqref{opt:lp} with objective $\underline{c}$. Therefore, we have
  $ \underline{c}^\top x^{\star} \ge \underline{c}^\top \hat{x}$.
  Together with $0 \leq \underline{c} \leq c^{\star} \le \bar{c}$ and
  $0 \leq x^{\star} \leq \bar{x}$, we obtain
  \begin{equation*}
    \bar{c}_i x^{\star}_i + \sum_{j \neq i} \bar{c}_j \bar{x}_j
    \ge (c^{\star})^\top x^{\star}
    \ge \underline{c}^\top x^{\star}
    \ge \underline{c}^\top \hat{x}.
    \qedhere
  \end{equation*}
\end{proof}

Lemma~\ref{lem:bounds:follower}\ref{lem:ub:follower} exploits the optimality
of the follower variables for the follower problem and provides upper bounds
for all follower variables $x_i$ with $\underline{c}_i > 0$.
Therefore, Lemma~\ref{lem:bounds:follower}\ref{lem:ub:follower} is only useful
if positive lower bounds on the leader variables are given, e.g., from $C$ or
Lemma~\ref{lem:bounds:leader}.
Lower bounds on $x$ are always given by $x \ge 0$, but
Lemma~\ref{lem:bounds:follower}\ref{lem:lb:follower} may provide
stronger bounds.

When solving a single-level reformulation like \eqref{opt:bilevel:KKT}
or \eqref{opt:bilevel:SD}, we introduce additional dual variables $\pi
\in \R^m$.
Similarly to Lemma~\ref{lem:bounds:follower}, the bounds on $\pi_i$ can
be strengthened for $b_i \neq 0$.

\begin{lemma}[Dual Variable Bounds] \label{lem:bounds:dual}
  Let $[\underline{\pi}, \bar{\pi}]$ be valid bounds on $\pi$,
  let $[\underline{c},\bar{c}]$ be valid bounds on $c$,
  let $\hat{x}$ be feasible for \eqref{opt:lp}, and
  let $(c^{\star}, x^{\star}, \pi^{\star})$ be an optimal solution of
  \eqref{opt:bilevel:KKT} or \eqref{opt:bilevel:SD}.
  \begin{enumerate}[label=(\alph*)]
  \item\label{lem:ub:dual} The following holds:
    \begin{equation} \label{eq:dual:ub}
      b_i \pi^{\star}_i
      \le \bar{c}^\top \hat{x}
      - \sum_{\substack{j \neq i \\ b_j > 0}} b_j \underline{\pi}_j
      - \sum_{\substack{j \neq i \\ b_j < 0}} b_j \bar{\pi}_j
      \quad\forall i \in [m].
    \end{equation}
  \item\label{lem:lb:dual}
    If $\hat{x}$ is optimal for~\eqref{opt:lp} with objective $\underline{c}$, then
    \begin{equation}
      b_i \pi^{\star}_i
      \ge \underline{c}^\top \hat{x}
      - \sum_{\substack{j \neq i \\ b_j > 0}} b_j \bar{\pi}_j
      - \sum_{\substack{j \neq i \\ b_j < 0}} b_j \underline{\pi}_j
      \quad\forall i \in [m].
    \end{equation}
  \end{enumerate}
\end{lemma}

\begin{proof}
  Since $(c^{\star},x^{\star}, \pi^{\star})$ is feasible for \eqref{opt:bilevel:SD}
  or equivalently for \eqref{opt:bilevel:KKT}, we have
  $(c^{\star})^\top x^{\star} \le (c^{\star})^\top \hat{x}$ as in the
  proof of Lemma~\ref{lem:bounds:follower}\ref{lem:ub:follower}.
  Additionally, we have by strong duality $b^\top \pi^{\star} =
  (c^{\star})^\top x^{\star}$.
  For~\eqref{opt:bilevel:SD}, this follows from weak duality together
  with the strong-duality constraint, and
  for~\eqref{opt:bilevel:KKT}, it follows from complementarity and
  primal feasibility.
  Together with $c^{\star} \le \bar{c}$ and $\underline{\pi} \le
  \pi^{\star} \le \bar{\pi}$, for all $i \in [m]$, we obtain
  \begin{equation*}
    b_i \pi^{\star}_i
    + \sum_{\substack{j \neq i \\ b_j > 0}} b_j \underline{\pi}_j
    + \sum_{\substack{j \neq i \\ b_j < 0}} b_j \bar{\pi}_j
    \le b^\top \pi^{\star}
    = (c^{\star})^\top x^{\star}
    \leq (c^{\star})^\top \hat{x}
    \leq \bar{c}^\top \hat{x},
  \end{equation*}
  which shows~\ref{lem:ub:dual}.

  To show~\ref{lem:lb:dual}, recall that $x^{\star}$ is feasible for \eqref{opt:lp}.
  Since $\hat{x}$ is optimal for \eqref{opt:lp} with objective
  $\underline{c}$ by assumption, we have $\underline{c}^\top x^{\star} \ge
  \underline{c}^\top \hat{x}$.
  Using $\underline{c} \le c^{\star}$, strong duality, and
  $\underline{\pi} \le \pi^{\star} \le \bar{\pi}$, for all $i
  \in [m]$, we obtain
  \begin{equation*}
    b_i \pi^{\star}_i
    + \sum_{\substack{j \neq i \\ b_j > 0}} b_j \bar{\pi}_j
    + \sum_{\substack{j \neq i \\ b_j < 0}} b_j \underline{\pi}_j
    \ge b^\top \pi^{\star}
    = (c^{\star})^\top x^{\star}
    \ge \underline{c}^\top x^{\star}
    \ge \underline{c}^\top \hat{x}.
    \qedhere
  \end{equation*}
\end{proof}

Note that Lemma~\ref{lem:bounds:dual} may produce upper or lower
bounds depending on the sign of $b_i$.


%% file: generalized-flow-energy-modeling.tex
\section{Tipping Points on Generalized Flows}
\label{sec:genflow}

\noindent
In this section, we consider a special combinatorial problem instead
of the general follower problem~\eqref{opt:lp}.
The setting is the following.
Let $G=(V,A)$ be a directed graph with node set $V$ and arc set $A
\subseteq V \times V$.
We denote by $\delta^{+}(v) \subseteq A$ (resp.\ $\delta^{-}(v) \subseteq A$) the set of
\emph{outgoing} (resp.\ \emph{incoming}) arcs for a node $v\in V$.
For every $a = (u, v) \in A$ we call $u$ the \emph{start} and $v$ the
\emph{end node} of $a$ and introduce a variable~$x_a$ describing the
amount of \emph{flow} sent via the arc.
Each arc has a nonnegative cost parameter $c_a \in \R_+$ that determines
the cost per unit of flow entering $a$ and a positive \emph{efficiency}
parameter $\mu_a \in \R_{> 0}$ describing what proportion of the flow
reaches the end node.
Every node $v \in V$ has a \emph{supply} value $b_v \in \R$.
Nodes with positive supply value are input nodes, where their input is
limited by $b_v$.
Nodes with $b_v = 0$ require flow conservation, while nodes with
negative supply are \emph{demand} nodes.
Further, we write $V^+ \define \Defset{v \in V}{b_v > 0}$ for the set
of supply nodes, $V^- \define \Defset{v \in V}{b_v < 0}$ for the
set of demand nodes, and $V^0 \define \Defset{v \in V}{b_v = 0}$ for
nodes with flow conservation.

In this paper we consider a \emph{network design}
variant of the problem with continuous capacities.
To this end, let $\mathcal{A} = (\mathcal{A}_i)_{i \in Z}$ be a
partition of the arcs $A$ with index set~$Z$.
For every $\mathcal{A}_i \in \mathcal{A}$ with $i \in Z$ we introduce
a variable $z_i$ controlling the capacity of all arcs $a \in
\mathcal{A}_i$.
Let $d_i\ge0$ denote the investment cost per unit of capacity
$z_i$ for $i\in Z$.
Summarizing, we consider the \emph{generalized minimum cost flow} problem:
\begin{subequations}
  \label{opt:genflow}
  \begin{align}
    \min_{x, z} \quad
    &\sum_{a \in A} c_a x_a + \sum_{i \in Z} d_i z_i
    && \\
    \text{s.t.} \quad
    &\sum_{a \in \delta^{+}(v)} x_a - \sum_{a \in \delta^{-}(v)} \mu_a
      x_a = b_v
    &&\forall v \in V^0 \cup V^-, \label{opt:genflow:flwconss1} \\
    &\sum_{a \in \delta^{+}(v)} x_a - \sum_{a \in \delta^{-}(v)} \mu_a
      x_a \leq b_v
    &&\forall v \in V^+, \label{opt:genflow:flwconss2} \\
    &0 \leq x_a \leq z_i
    &&\forall a \in \mathcal{A}_i, i \in Z. \label{opt:genflow:capconss}
  \end{align}
\end{subequations}
In contrast to the standard formulation of the generalized min-cost
flow problem from the literature~\parencite{Ahuja1993, Goldberg1988},
we state the supply constraints~\eqref{opt:genflow:flwconss2} with an
inequality instead of equality.
In fact, this is a special case of the version with equalities, since
every instance of \eqref{opt:genflow} can be transformed into the
equality version by introducing loops with cost~$0$, infinite capacity,
and efficiency of, e.g., $0.5$ at every supply node.
For this paper we choose the formulation with inequalities because in
the context of energy systems it is often preferred to reduce the
imports rather than burn the excess.

Introducing $-\alpha \in \R^V$ as dual variables corresponding to the flow
conservation constraints and $\beta \in \R^A_+$ corresponding to the capacity
constraints, the dual of \eqref{opt:genflow} can be formulated as
\begin{subequations}
  \begin{align}
    \max_{\alpha,\beta} \quad
    & - \sum_{v\in V} b_v\alpha_v \\
    \text{s.t.} \quad
    & \mu_a\alpha_v - \alpha_u - \beta_a \le c_a
    && \forall a = (u,v) \in A, \label{eq:genflow_dual:ctr_begin} \\
    &\sum_{a \in \mathcal{A}_i} \beta_a \le d_i
    && \forall i \in Z, \\
    &\alpha_v \ge 0
    && \forall v\in V^+, \\
    &\beta \ge 0.
    && \label{eq:genflow_dual:ctr_end}
    \end{align}
\end{subequations}

\subsection{Single-Level Reformulations}

We now state all three single-level reformulations
of~\eqref{opt:bilevel} for the generalized min-cost flow
problem~\eqref{opt:genflow}.
To this end, let $\tilde{c} \in \R_+^A$ (resp.\ $\tilde{d}\in\R_+^Z$)
be the nominal operational-cost (resp.\ investment-cost) vector.

The KKT reformulation~\eqref{opt:bilevel:KKT} for the generalized flow
problem reads
\begingroup
\allowdisplaybreaks
\begin{subequations}
  \begin{align}
    \min_{c, d, x, z, \alpha, \beta} \quad
    & \big\lVert (c,d) - (\tilde{c},\tilde{d}) \big\rVert_p \\
    \text{s.t.} \quad
    & (x, z)\in D, \, (c, d) \in C, \\
    &\sum_{a \in \delta^{+}(v)} x_a - \sum_{a \in \delta^{-}(v)} \mu_a
      x_a = {b}_v,
    &&\forall v \in V^0 \cup V^-, \\
    &\sum_{a \in \delta^{+}(v)} x_a - \sum_{a \in \delta^{-}(v)} \mu_a
      x_a \leq {b}_v,
    &&\forall v \in V^+, \\
    & 0 \le x_a \leq z_i
    &&\forall a \in \mathcal{A}_i, i \in Z, \\
    & \mu_a\alpha_v - \alpha_u - \beta_a \le c_a
    && \forall a = (u,v) \in A, \\
    &\sum_{a \in \mathcal{A}_i} \beta_a \le d_i
    && \forall i \in Z, \\
    &\alpha_v \ge 0
    && \forall v \in V^+, \\
    &\beta_a \ge 0
    && \forall a \in A, \\
    & \Bigg( b_v - \Bigg( \sum_{a \in \delta^{+}(v)} x_a - \sum_{a \in
      \delta^{-}(v)} \mu_a x_a \Bigg) \Bigg) \alpha_v = 0
    && \forall v \in V^+, \label{eq:genflow:kkt:complementarity1} \\
    & (z_i - x_a) \beta_a = 0
    && \forall a \in \mathcal{A}_i, i \in Z, \label{eq:genflow:kkt:complementarity2} \\
    & x_a (c_a - (\mu_a\alpha_v - \alpha_u - \beta_a)) = 0
    && \forall a = (u,v) \in A, \label{eq:genflow:kkt:complementarity3} \\
    & z_i \Bigg(d_i - \sum_{a \in \mathcal{A}_i} \beta_a \Bigg) = 0
    && \forall i \in Z. \label{eq:genflow:kkt:complementarity4}
  \end{align}
\end{subequations}
\endgroup

The strong-duality reformulation~\eqref{opt:bilevel:SD} for the
generalized flow problem is given by

\begingroup
\allowdisplaybreaks
\begin{subequations}
  \begin{align}
    \min_{c, d, x, z, \alpha, \beta} \quad
    & \big\lVert (c,d) - (\tilde{c},\tilde{d}) \big\rVert_p \\
    \text{s.t.} \quad
    & (x, z)\in D, \, (c, d) \in C, \\
    &\sum_{a \in \delta^{+}(v)} x_a - \sum_{a \in \delta^{-}(v)} \mu_a x_a = b_v
    &&\forall v \in V^0 \cup V^-, \ \\
    &\sum_{a \in \delta^{+}(v)} x_a - \sum_{a \in \delta^{-}(v)} \mu_a
      x_a \leq b_v
    &&\forall v \in V^+, \\
    &0 \le x_a \leq z_i
    &&\forall a \in \mathcal{A}_i, i \in Z, \\
    & \mu_a\alpha_v - \alpha_u - \beta_a \le c_a
    && \forall a = (u,v) \in A, \\
    &\sum_{a \in \mathcal{A}_i} \beta_a \le d_{i}
    && \forall i \in Z, \\
    &\alpha_v \ge 0
    && \forall v \in V^+, \\
    &\beta_a \ge 0
    && \forall a\in A, \\
    & c^\top x + d^\top z \le - b^\top \alpha.
  \end{align}
\end{subequations}
\endgroup

The value-function reformulation~\eqref{opt:bilevel:value} for the
generalized flow problem reads
\begingroup
\allowdisplaybreaks
\begin{subequations}
  \begin{align}
    \min_{c, d, x, z, \nu} \quad
    & \big\lVert (c,d) - (\tilde{c},\tilde{d}) \big\rVert_p \\
    \text{s.t.} \quad
    & (x, z)\in D, \, (c, d) \in C, \\
    &\sum_{a \in \delta^{+}(v)} x_a - \sum_{a \in \delta^{-}(v)} \mu_a x_a = b_v
    &&\forall v \in V^0 \cup V^-, \ \\
    &\sum_{a \in \delta^{+}(v)} x_a - \sum_{a \in \delta^{-}(v)} \mu_a
      x_a \leq b_v
    &&\forall v \in V^+, \\
    &0 \le x_a \leq z_i
    &&\forall a \in \mathcal{A}_i, i \in Z, \\
    & c^\top x + d^\top z = \nu,
    && \\
    & \nu \le \varphi(c, d).
  \end{align}
\end{subequations}
\endgroup

\subsection{Problem-Specific Variable Bounds}

In this section we extend the general discussion of variable bounds
to the specific structure of~\eqref{opt:genflow} as the
follower problem instead of~\eqref{opt:lp}.
To this end, we introduce some notation:
Let $\supp(x) \define \Defset{a \in A}{x_a > 0}$ denote the \emph{support} of a vector $x \in \R_+^A$.
We write $\norm{x_E}_0 \define \card{\supp(x_E)}$
for the cardinality of the support of~$x_E$ for~$E \subseteq A$, and $\norm{x}_0 = \norm{x_A}_0$.
Further, for a given flow vector $x\in \R^A_+$, we call
$\sum_{a\in \delta^+(v)}x_a - \sum_{a\in \delta^-(v)}\mu_a x_a$
the \emph{imbalance} at $v \in V$.
We define a \emph{walk} $W = (a_0, \ldots, a_{\card{W} - 1})$ in
$(V,A)$ as a sequence of arcs such that the start of $a_i$ is the end
of $a_{i-1}$ for all $i\in \{1, \ldots, \card{W}-1\}$.
We call a walk a \emph{path} if it traverses every node at most once.
A walk is called a \emph{cycle} if the start of its first arc and the end of its last arc are
the same and no other node is traversed more than once.
For any walk $W$ we define $\mu_{W} \define \prod_{a \in W} \mu_a$
as the \emph{total efficiency} of $W$.
We call a cycle $K$ \emph{flow generating} if $\mu_K > 1$, \emph{flow
    consuming} if $\mu_K < 1$, and \emph{flow conserving} if $\mu_K = 1$.

We can show that an optimal solution of the generalized flow problem does not send
positive flow on every arc of a cycle if the cost of doing so is positive and no
flow can be generated.

\begin{lemma} \label{lem:bounds:card}
    Let every cycle in $G=(V, A)$ be either flow consuming or conserving.
    Let $(c^{\star}, d^{\star}, x^{\star}, z^{\star})$ be an optimal solution for
    \eqref{opt:bilevel}.
    For every cycle $K$ in $G$ with $\sum_{a\in K}c_a^\star>0$, we have
    \begin{equation}
        \norm{x^{\star}_{K}}_0 \leq \card{K} - 1.
    \end{equation}
\end{lemma}

\begin{proof}
    Note that $(x^{\star}, z^{\star})$ is optimal for~\eqref{opt:genflow} with objective
    ($c^{\star}, d^{\star})$.
    Assume that there exists a cycle $K$ with $\sum_{a\in K}c_a^\star>0$
    such that $\norm{x^{\star}_K}_0 \geq \card{K}$, i.e.,
    $x^{\star}_a > 0$ for all $a \in K$.
    Since $\norm{x^{\star}_K}_0$ is at most $\card{K}$ by
    definition, we have $\norm{x^{\star}_K}_0 = \card{K}$.
    We will show in the following that there exists a flow vector $y \in \R^A$
    which is positive on arcs in $K$ such that $(x^{\star} - y, z^{\star})$
    is feasible for \eqref{opt:genflow} and has a
    smaller objective value than $(x^{\star}, z^{\star})$ contradicting the
    optimality of $(x^{\star}, z^{\star})$.
    To this end, we distinguish two cases.

    If $\mu_K = 1$, sending flow around the cycle does not create an excess or deficit
    at any node.  Let $K = (a_0, \ldots, a_{\card{K} - 1})$ and define
    $\mathcal{K} \define \{0, \dots, \card{K}-1\}$. Further, define
    \[
    \gamma \define \min_{\ell \in \mathcal{K}} \ x^{\star}_{a_\ell} \prod_{i=0}^{\ell - 1} \mu_{a_i}^{-1},
    \]
    i.e., $\gamma$ is the largest amount of flow that can be sent from $a_0$ along $K$,
    without exceeding any $x^{\star}_{a_\ell}$ for $\ell \in \mathcal{K}$.
    We define $y \in \R^A_+$ as follows
    \[
    y_a \define
    \begin{cases}
        \gamma \prod_{i=0}^{\ell - 1} \mu_{a_i}, & \text{if } a = a_\ell,\; \ell \in \mathcal{K}, \\
        0, & \text{otherwise},
    \end{cases}
    \]
    and define the reduced flow $x \define x^\star - y$.
    \begin{claim} \label{claim:1}
        The pair $(x, z^{\star})$ is feasible for~\eqref{opt:genflow}.
    \end{claim}
    \begin{proof}[Proof of the claim]
        The capacity constraint $x_a \le z^{\star}_i$ for $a \in
        \mathcal{A}_i$ is trivially satisfied since $y \ge 0$.
        Nonnegativity holds since $x_a = x^{\star}_a \ge 0$ for $a
        \notin K$ and for $\ell \in \mathcal{K}$, we have
        \[
        x_{a_\ell}
        = x^{\star}_{a_\ell} - \gamma \prod_{i=0}^{\ell - 1} \mu_{a_i}
        \ge x^{\star}_{a_\ell} - x^{\star}_{a_\ell} \prod_{j=0}^{\ell - 1}
        \mu_{a_j}^{-1} \prod_{i=0}^{\ell - 1} \mu_{a_i} = 0.
        \]
        We proceed with showing that $y$ satisfies the flow conservation constraints
        \[
        \sum_{a \in \delta^{+}(v)} y_a - \sum_{a \in \delta^{-}(v)} \mu_a y_a = 0\quad \forall\, v\in V.
        \]
        For nodes without adjacent cycle arcs both sums are zero, otherwise each sum
        contains exactly one positive term corresponding to adjacent arcs in~$K$.
        The sum then simplifies for all $\ell \in \mathcal{K}$ to
        \[
        y_{a_{\ell}} - \mu_{a_{\ell-1}} y_{a_{\ell-1}}
        = \gamma \prod_{i=0}^{\ell - 1} \mu_{a_i}
        - \mu_{a_{\ell-1}} \gamma \prod_{i=0}^{\ell - 2} \mu_{a_i} = 0,
        \]
        where we take indices of $a_\ell$ and the upper limits of the
        products mod $\card{K}$. Because the imbalance of $y$ is 0 at
        every node, subtracting $y$ from $x^\star$ yields that $x$
        satisfies flow conservation in~\eqref{opt:genflow}.
    \end{proof}

    The claim and optimality of $(x^{\star}, z^{\star})$ lead to a contradiction, because
    $(x, z^{\star})$ is feasible for \eqref{opt:genflow} and
    $$(c^{\star})^\top x + (d^{\star})^\top z^{\star}
    = (c^{\star})^\top x^{\star} - (c^{\star})^\top y + (d^{\star})^\top z^{\star}
    < (c^{\star})^\top x^{\star} + (d^{\star})^\top z^{\star}.$$
    The inequality holds due to $c^{\star}$, $y \ge 0$ and
    $c^{\star}_{\Bar{a}}$, $y_{\Bar{a}} > 0$ for at least one arc $\Bar{a} \in K$.

    If $\mu_K < 1$, decreasing the flow on the cycle is in general not sufficient, because flow
    will not be conserved on a flow consuming cycle.
    Since the graph does not contain any flow generating cycle, it follows from \textcite{Goldberg1988} that there exists a (possibly empty) path $P$ connecting a supply node $s \in V^+$ with $K$
    via arcs with positive flow value ($x^{\star}_a > 0$ for all $a \in P$).
    Without loss of generality, assume $P = (e_1, \ldots, e_f)$ is an $s$--$u$ path,
    where $u$ is the
    start node of $a_0$, the first cycle arc (otherwise, relabel the arcs in~$K$).
    If $K$ contains a supply node, we choose $s$ on $K$ and let $P$ be empty, i.e., $u = s$, $f = 0$, and $\mu_P = 1$.
    We can also assume that $P$ and $K$ are disjoint in arcs and share exactly one common node $u$.
    Otherwise, we truncate $P$ at its first node on~$K$ and relabel
    the arcs of $K$ such that $a_0$ starts at this node.
    Again, we can define the maximal value~$\gamma$ that can be sent
    via $P$ and $K$ such that we never exceed $x^{\star}$.
    For $e_k \in P$ we have
    $\gamma \le x^{\star}_{e_k} \prod_{i=1}^{k - 1} \mu_{e_i}^{-1}$.
    For arcs in $K$ we have the following: If $\gamma\, \mu_P$ units of flow reach
    $u$, then $\delta$ units of flow have to be sent around $K$ such that $\gamma\, \mu_P$
    units are lost in the cycle to satisfy flow conservation at $u$,
    i.e., $\delta - \delta\, \mu_K = \gamma\, \mu_P$.
    We obtain $\gamma = \delta\, (1 - \mu_K) / \mu_P$.
    The value $\delta$ is bounded by the flow values in the cycle $K$ as before. For
    $a_k \in K$ we have:
    $\delta \leq x^{\star}_{a_k} \prod_{i=0}^{k - 1} \mu_{a_i}^{-1}$.
    Combining the two inequalities yields:
    \[
    \gamma \define \min \Set{
        \min_{k \in [f]} x^{\star}_{e_k} \prod_{i=1}^{k - 1} \mu_{e_i}^{-1}, \
        \frac{1 - \mu_K}{\mu_P} \, \min_{k \in \mathcal{K}} x^{\star}_{a_k}
        \prod_{i=0}^{k - 1} \mu_{a_i}^{-1} },
    \]
    where the minimum over the path is $+ \infty$, if $P$ is empty.
    Based on $\gamma$, we can now define a flow vector $y \in \R^A$ similarly to before:
    \[
    y_a \define
    \begin{cases}
        \gamma \prod_{i=1}^{k - 1} \mu_{e_i},
        & \text{if } a = e_k, k \in [f],
        \\
        \frac{\mu_P}{1 - \mu_K}\, \gamma \prod_{i=0}^{k - 1} \mu_{a_i},
        & \text{if } a = a_k, k \in \mathcal{K},
        \\
        0, & \text{otherwise.}
    \end{cases}
    \]
    Again, define $x \define x^{\star} - y$.

    \begin{claim}
        The pair $(x, z^{\star})$ is feasible for~\eqref{opt:genflow}.
    \end{claim}

    \begin{proof}[Proof of the claim]
        It is easy to see that $y \ge 0$ and therefore $x_a \le z^{\star}_i$ for
        $a \in \mathcal{A}_i$.
        One can also verify $x \ge 0$ directly due to the definition of $\gamma$.
        For all vertices not affected by $P$ or $K$, the imbalance of $y$ is $0$, so $x$
        satisfies the constraints~\eqref{opt:genflow:flwconss1}
        and~\eqref{opt:genflow:flwconss2} at such nodes trivially.
        Since $P$ and $K$ share exactly one common node $u$, flow conservation holds for
        all nodes except $s$ and $u$ on~$P$ and~$K$ by the construction of $y$
        similarly to the proof of Claim~\ref{claim:1}.
        We verify the flow conservation at node $u$ (if~$P$ is nonempty) and the supply inequality at node $s$.
        If $P$ is nonempty, we have two entering arcs at $u$ with positive flow value $e_f$
        and $a_{\card{K} -1}$ and one outgoing arc with positive flow
        $a_0$.
        This yields
        \[
        y_{a_0} - \mu_{e_f} y_{e_f} - \mu_{a_{\card{K} - 1}} y_{a_{\card{K} - 1}}
        = \frac{\mu_P}{1 - \mu_K}\, \gamma - \gamma\, \mu_P - \frac{\mu_P}{1 - \mu_K}\, \gamma\, \mu_K
        = 0.
        \]
        At $s$, the imbalance of $y$ is $\gamma > 0$.
        If $P$ is nonempty, this is $y_{e_1} = \gamma$; otherwise $s = u$ and
        $y_{a_0} - \mu_{a_{\card{K}-1}} y_{a_{\card{K}-1}} = \frac{\gamma}{1-\mu_K}(1 - \mu_K) = \gamma$.
        Hence, subtracting $y$ preserves~\eqref{opt:genflow:flwconss2}.
        Summarizing, subtracting $y$ from $x^\star$ yields that $x$
        satisfies \eqref{opt:genflow:flwconss1} and \eqref{opt:genflow:flwconss2}.
    \end{proof}
    Again, the optimality of $(x^{\star}, z^{\star})$ leads to a
    contradiction with the same reasoning as for the other case.
\end{proof}

As a consequence, we can compute cardinality constraints for all cycles
containing an arc with positive leader variable, i.e., arcs $a\in A$
where positive lower bounds $\underline{c}_a > 0$ are available.
Cardinality constraints may allow us to add cuts
improving the LP relaxation of a single-level reformulation.

We can use Lemma~\ref{lem:bounds:card} to obtain finite bounds on all
flow variables $x$ based on the graph structure and demand values.
The idea is that in a cycle-free solution, the flow
value on a specific arc is bounded by the worst-case efficiencies of
all paths starting with this arc and leading to a demand node.
For two nodes $u$, $w \in V$ we define $\mathcal{P}_{uw}$ as
the set of paths from $u$ to $w$.
Similarly, for a given arc $a \in A$, we denote by $\mathcal{P}_a$ the
set of paths containing arc $a$.

\begin{theorem}\label{thm:bounds:flow}
    Let $(c^{\star}, d^{\star}, x^{\star}, z^{\star})$ be an optimal
    solution to~\eqref{opt:bilevel}.
    Let $\mu_K \leq 1$ and $\sum_{a\in K}c_a^\star>0$ for every cycle $K$ in
    $G$.
    If the imbalances of $x^\star$ at every supply node $v \in V^+$ are nonnegative, the inequality
    \begin{equation}
        x^{\star}_a \leq - \sum_{v \in V^-} \mu_{a, v}^{-1} b_v
    \end{equation}
    holds for every $a = (u, w) \in A$,
    where $\mu_{a, v} \define \min_{P\in \mathcal{P}_{uv} \cap \mathcal{P}_a} \mu_P$
    describes the minimal efficiency of a path from~$u$ to~$v$ starting
    with arc~$a$. If no such path exists, set
    $\mu_{a,v}=+\infty$ and $\mu_{a,v}^{-1}=0$.
\end{theorem}

\begin{proof}
    Lemma~\ref{lem:bounds:card} implies
    that $\supp(x^\star)$ is acyclic. Since the imbalances
    at supply nodes are nonnegative, the flow vector~$x^\star$ can be decomposed into flows on paths from supply nodes in~$V^+$
    to demand nodes in~$V^-$~\parencite{Goldberg1988}.
    Let $y \ge 0$ be such a path-based solution, where $y_P$ denotes the amount of flow that reaches the end of path $P$.
    Further, let $y_{P,a}$ denote the amount of flow on arc~$a$
    within path $P$.
    The decomposition satisfies:
    \begin{equation} \label{eq:decomp}
        x^\star_a = \sum_{t \in V^-} \sum_{s \in V^+}
        \sum_{\substack{P \in \mathcal{P}_{st}:\\ a \in P}} y_{P,a}.
    \end{equation}
    For $a \in P$, we have $y_{P,a} = \mu_{P_{[ut]}}^{-1}
    \, y_P$, where $P_{[ut]}$ is the $u$--$t$ sub-path of $P$.
    The demand constraint at node $t$ is satisfied by the sum of the
    incoming path variables for all $s$--$t$ paths, since flow is
    conserved along every path at its inner nodes. Therefore, it can be
    stated using the path-based variables by:
    \begin{equation} \label{eq:demand:path}
        b_t = - \sum_{s \in V^+} \sum_{P \in \mathcal{P}_{st}} y_P
        \quad \forall t \in V^-.
    \end{equation}
    Using the above identities, we get
    \begin{align*}
        x^\star_a \overset{\eqref{eq:decomp}}{=} \sum_{t \in V^-} \sum_{s \in V^+}
        \sum_{\substack{P \in \mathcal{P}_{st}:\\ a \in P}} y_{P,a}
        &= \sum_{t \in V^-} \sum_{s \in V^+}
        \sum_{\substack{P \in \mathcal{P}_{st}:\\ a \in P}} \mu_{P_{[ut]}}^{-1} \, y_P \\
        &\leq \sum_{t \in V^-} \sum_{s \in V^+}
        \sum_{\substack{P \in \mathcal{P}_{st}:\\ a \in P}} \mu_{a, t}^{-1} \, y_P \\
        &\leq \sum_{t \in V^-} \mu_{a, t}^{-1}
        \sum_{s \in V^+} \sum_{P \in \mathcal{P}_{st}} y_P \\
        &\overset{\eqref{eq:demand:path}}{=} - \sum_{t \in V^-} \mu_{a, t}^{-1} b_t.
        \qedhere
    \end{align*}
\end{proof}
The assumption of nonnegative imbalances of~$x^\star$ at supply nodes cannot be dropped.
It is a consequence of the relaxed formulation~\eqref{opt:genflow}, in contrast to the
version with fixed imbalances at every node.
Supply nodes in~\eqref{opt:genflow} are not forced to act as supplies, but may also act as additional sinks.
For the generalized flow problem alone, this can be neglected if there are no flow generating
cycles and the costs are nonnegative, since then there always exists an optimal solution
with nonnegative imbalances at all supply nodes.
In the bilevel setting with an arbitrary target set~$D$, however,
such a solution need not lie in~$D$.
In energy models, supply nodes $v \in V^+$ often have no incoming arcs,
in which case the assumption is trivially satisfied by every feasible solution.

Note that the bounds in Theorem~\ref{thm:bounds:flow} depend on the
value $\mu_{a, v}$ for all pairs $a = (u,w) \in A$ and $v \in V^-$.
For pairs admitting such a path, applying the logarithm yields
\[
\log \mu_{a, v}
= \log \min_{P\in \mathcal{P}_{uv} \cap \mathcal{P}_a} \prod_{e \in P} \mu_e
= \min_{P\in \mathcal{P}_{uv} \cap \mathcal{P}_a} \sum_{e \in P} \log \mu_e
= \log \mu_a + \min_{\substack{P\in \mathcal{P}_{wv} \\ P\text{ avoids }u}} \sum_{e \in P} \log \mu_e
\]
such that $\mu_{a,v}$ can be computed by finding the shortest simple path
from $u$ to $v$ starting with arc $a$ using the arc costs $\log \mu_e$
for all arcs $e \in A$.
The assumption $\mu_K \le 1$ implies $\sum_{e \in K} \log \mu_e \le 0$
for every cycle $K$.
Thus, the problem is a shortest simple path
problem with negative cost cycles, which is NP-hard in general.
If $\mu_K = 1$ for all cycles $K$ (every cycle is flow conserving) the exact bounds from
Theorem~\ref{thm:bounds:flow} can be computed in polynomial time.
A weaker but easy to compute version is given by the following corollary.

\begin{corollary} \label{cor:bounds:flow}
    Let $(c^{\star}, d^{\star}, x^{\star}, z^{\star})$ be an optimal solution
    to~\eqref{opt:bilevel} such that the assumptions of
    Theorem~\ref{thm:bounds:flow} hold.
    Let $k\in\{0,\ldots,|A|\}$ be an upper bound on the number of arcs
    in a path in $(V,A)$.
    Then, the following inequality holds for every $a \in A$:
    \begin{equation}
        x^{\star}_{a} \leq - \max_{\substack{E \subseteq A \\ \card{E} = k}}
        \; \prod_{e \in E} \min\{ \mu_e, 1 \}^{-1}
        \sum_{\substack{v \in V \\ b_v < 0}} b_v.
    \end{equation}
\end{corollary}

\begin{proof}
    Let $a = (u, w)$ and $v\in V$.
    If no path from~$u$ to~$v$ starting with~$a$ exists, then
    $\mu_{a,v}^{-1} = 0$.
    Otherwise, it holds that
    \begin{align*}
        \mu_{a, v} 
        \ge \min_{P\in \mathcal{P}_{uv}} \mu_P
        &\ge \min_{P\in \mathcal{P}_{uv}} \prod_{e \in P} \min\{ \mu_e, 1 \} \\
        &\ge \min_{\substack{E \subseteq A \\ \card{E} \leq k}} \; \prod_{e \in E} \min\{ \mu_e, 1 \}
        = \min_{\substack{E \subseteq A \\ \card{E} = k}} \; \prod_{e \in E} \min\{ \mu_e, 1 \},
    \end{align*}
    where the last equality holds since all factors are at most~$1$.
    In both cases, we obtain
    \begin{equation*}
        \mu_{a,v}^{-1} \leq \max_{\substack{E \subseteq A \\ \card{E} = k}}
        \; \prod_{e \in E} \min\{ \mu_e, 1 \}^{-1}.
    \end{equation*}
    Since $b_v < 0$ for all $v \in V^-$, Theorem~\ref{thm:bounds:flow} yields
    \begin{equation*}
        x^{\star}_a
        \le - \sum_{v \in V^-} \mu_{a, v}^{-1} b_v
        \le - \max_{\substack{E \subseteq A \\ \card{E} = k}}
        \; \prod_{e \in E} \min\{ \mu_e, 1 \}^{-1}
        \sum_{v \in V^-} b_v. \qedhere
    \end{equation*}
\end{proof}

The bounds from Corollary~\ref{cor:bounds:flow} can be computed in
polynomial time by finding the $k$ smallest arc efficiencies.
For specific graphs, the maximal path length can be bounded, alternatively
$k = \min\{ \card{A}, \card{V}-1 \}$ is always applicable.

Considering the design variables $z$, we can obtain upper bounds for variables where the
corresponding leader variable is positive.
\begin{lemma} \label{lem:bounds:design}
    Let $[\underline{d}, \bar{d}]$ and $[\underline{x}, \bar{x}]$ be
    valid variable bounds on~$d$ and~$x$ for all optimal solutions
    of~\eqref{opt:bilevel}.
    Let $\underline{d}_i > 0$ for some $i \in Z$.
    Then, every optimal solution $(c^{\star}, d^{\star}, x^{\star}, z^{\star})$
    for \eqref{opt:bilevel} satisfies
    \begin{equation}
        z^{\star}_{i} \leq \max_{a \in \mathcal{A}_i} \bar{x}_a.
    \end{equation}
\end{lemma}

\begin{proof}
    Assume that the statement of the lemma does not hold for some $i\in
    Z$ with $\underline{d}_i > 0$.
    Then, there exists an optimal solution $(c^{\star}, d^{\star}, x^{\star},
    z^{\star})$ to \eqref{opt:bilevel} with
    \begin{equation*}
        z^{\star}_{i} > \max_{a \in \mathcal{A}_i} \bar{x}_a \ge \max_{a \in
            \mathcal{A}_i} x^{\star}_a.
    \end{equation*}
    Decreasing $z^{\star}_{i}$ to $\max_{a \in \mathcal{A}_i} x^{\star}_a$
    provides a different feasible solution for \eqref{opt:genflow}
    parameterized with $(c^{\star}, d^{\star})$ with improved objective
    value since $d^{\star}_i \ge \underline{d}_i > 0$.
    Therefore~$(x^{\star}, z^{\star})$ was not optimal for the follower
    problem and $(c^{\star}, d^{\star}, x^{\star}, z^{\star})$ not feasible for
    \eqref{opt:bilevel}.
\end{proof}


%% file: comp-study.tex
\section{Computational Study}
\label{sec:computation}

\noindent
In this section, we illustrate the practical usefulness
of the presented model and evaluate the performance of the different
single-level reformulations.
All of the above bounding techniques have been implemented in
\textsf{SCIP}~\parencite{Achterberg2007, SCIP10} using the \textsf{Python} interface \textsf{PySCIPOpt}~\parencite{Pyscipopt}.
For the computations, we use \textsf{PySCIPOpt}~6.3.0 with \textsf{Python}~3.14.3 and a prerelease version
of \textsf{SCIP}~10.1.1, using \textsf{CPLEX}~22.1.2.0 as LP-solver and \textsf{Ipopt}~3.14.21~\parencite{ipopt} as NLP-solver.
All experiments were run single-threaded on a Linux cluster with 3.5 GHz Intel Xeon
E5-1620 Quad-Core CPUs, having 32~GB main memory and 10~MB cache each.
We use \textsf{SCIP} with its default settings, presolvers, and
separators.
Our implementation can be found at \url{https://github.com/dopt-TUDa/TippingPoints-GMCF/}.

To model the complementarity constraints in~\eqref{opt:bilevel:KKT}, we use
\textsf{SCIP}'s SOS1 constraint handler, which enforces the SOS1 constraints by branching on the complementarities.
In the strong-duality and value-function reformulations, the nonlinear constraint
handler branches on the variables appearing in the nonlinear products.
For~\eqref{opt:bilevel:value}, we extend \textsf{SCIP} with an additional constraint
handler to implement the value-function constraint $\nu \le \varphi(c)$
in~\eqref{opt:bilevel:value}.
This constraint handler checks, enforces, and separates a given candidate solution
$(\hat{c}, \hat{x}, \hat{\nu})$ of~\eqref{opt:bilevel:value} satisfying the
nonlinear constraint $\hat{c}^\top \hat{x} = \hat{\nu}$ by solving the follower
problem~\eqref{opt:lp} with objective~$\hat{c}$ to compute $\varphi(\hat{c})$.
If $\hat{\nu} \leq \varphi(\hat{c})$, the solution $(\hat{c}, \hat{x},
\hat{\nu})$ satisfies the value-function constraint.
Otherwise, a minimizer $\tilde{x} \in S(\hat{c})$ satisfies
$\hat{c}^\top \tilde{x} = \varphi(\hat{c}) < \hat{c}^\top \hat{x} = \hat{\nu}$ and
therefore yields the cutting plane $\nu \le c^\top \tilde{x}$, which is valid for every
feasible solution $(c, x, \nu)$ of~\eqref{opt:bilevel:value} and cuts off the
candidate solution $(\hat{c}, \hat{x}, \hat{\nu})$.

Further, the leader variable bounds from Lemma~\ref{lem:bounds:leader} are
propagated whenever an incumbent solution is found.
To apply Lemma~\ref{lem:bounds:follower}\ref{lem:ub:follower} and
Lemma~\ref{lem:bounds:dual}\ref{lem:ub:dual}, we obtain $\hat x$ by
solving~\eqref{opt:lp} with objective coefficients $\bar c$, thereby
minimizing the right-hand sides of the corresponding bounding
inequalities.
The cycle constraints from Lemma~\ref{lem:bounds:card} are created
once at the beginning heuristically.
For every arc $a \in A$ with a positive lower bound on the corresponding
leader variable ($\underline{c}_a > 0$), we generate at most one cycle
constraint by traversing the graph via depth-first search, starting
with arc $a$ and ignoring arcs that are already fixed to zero.
The bound from Theorem~\ref{thm:bounds:flow} is NP-hard to compute,
therefore, we apply Corollary~\ref{cor:bounds:flow} with
$k = \min\{\card{A}, \card{V} - 1\}$.
To verify the assumptions of the statement, we check whether the set
of arcs whose leader cost may be zero is acyclic and the supply nodes
have no incoming arcs.
If both conditions are satisfied, the corollary is applicable and the
corresponding bound is propagated.

\subsection{Case Study: Gas Boiler}

We evaluate the performance of the presented methods on a power-to-heat model with two main
conversion processes generating heat energy.
The instance, provided by Siemens in the context of a joint research project, models
the satisfaction of the heat demands (via hot water) of private households and industry over
a one-year time horizon.
In this instance, water can either be heated by a gas boiler or by a heat pump consuming
electricity.
The necessary gas and electricity can be purchased in unlimited quantities for fixed costs per unit from a grid.
Alternatively, electricity can be obtained from solar energy, where the maximal electricity output
is then limited by the installed PV capacity and the availability of solar energy based on
weather data.
Additionally, we introduce storage units for electricity and hot water.

This case study asks the following question:

\begin{quote}
    \emph{What is the minimal change of the investment costs of the gas
        boiler and the heat pump w.r.t.\ the Euclidean norm such that an
        optimal solution does not use the gas boiler any more?}
\end{quote}

The problem is modeled as a generalized flow with network design variables as described in
Section~\ref{sec:genflow}. Here, the nodes of the graph represent different commodities (gas,
electricity, and hot water), the corresponding input and output nodes, and the storage units,
each at every time step in the planning horizon.
Demands and supplies can directly be assigned to the input and output nodes of the different
commodities. The arcs in the network correspond to the different conversion processes as described
above, the import of a commodity from an input node, or the usage at an output node.
Note that input nodes have no incoming arcs, satisfying the imbalance assumption of Theorem~\ref{thm:bounds:flow} trivially.
Additionally,
for every storage unit, we introduce arcs for charging the unit with a commodity and discharging it at
every time step and one for keeping the commodity within the storage unit until the next time step.
The arc efficiencies are naturally given by the conversion rates of the conversion process, the
availability of solar energy, or by the storage efficiencies (for charging, discharging, and storing).
The model size grows when increasing the number of time steps within the planning horizon.
Time series for demands, import costs, and availabilities of solar energy lead to
different network parameters at different time steps.
Note that consecutive time steps are exclusively coupled via storage units for electricity and hot water.
We assume periodic storage operation by linking the last and the first time step via arcs
for every storage unit.
The network naturally satisfies the assumptions of this paper.
In particular, all nominal cost parameters are nonnegative and every cycle has an
efficiency of at most 1.
Precisely, every cycle within the model is induced by the cyclic storage assumption, since a single-timestep network does not contain any cycle.

We consider the follower (energy) model with a temporal resolution of 365 time steps,
i.e., one time step for each day within a year.
In the considered case study, an optimal, i.e., cost-minimal, solution using the nominal cost data
relies heavily on the gas boiler to heat water for satisfying the demand for heat energy.
The alternative heat pump is not used under nominal costs.
Let $h \in Z$
(resp.\ $g \in Z$) be the index of the design variable modeling the capacity of the heat pump
(resp.\ the gas boiler).
The nominal values we use for the capacity expansion are
$d_{h} = \SI{600}{\text{\euro}\per\kilo\watt}$ and $d_{g} = \SI{180}{\text{\euro}\per\kilo\watt}$.
Depending on the investment costs, electricity prices, and gas prices, an
optimal solution relies more or less on the gas boiler and the
heat pump to satisfy the heat energy demand.
To that end,
the set of desired follower solutions is defined by
\begin{equation}
  D \define \Set{(x, z): z_g = 0},
\end{equation}
and the leader's feasible set is given by
\begin{equation}
  C \define \{(c, d) :
  c = \tilde{c},\;
  d_j = \tilde{d}_j \; \forall j \in Z \setminus \{h, g\},\;
  d_h,\, d_g \ge 0\}.
\end{equation}
We use the $\ell_2$-norm to define the objective function, i.e., we set $p = 2$.

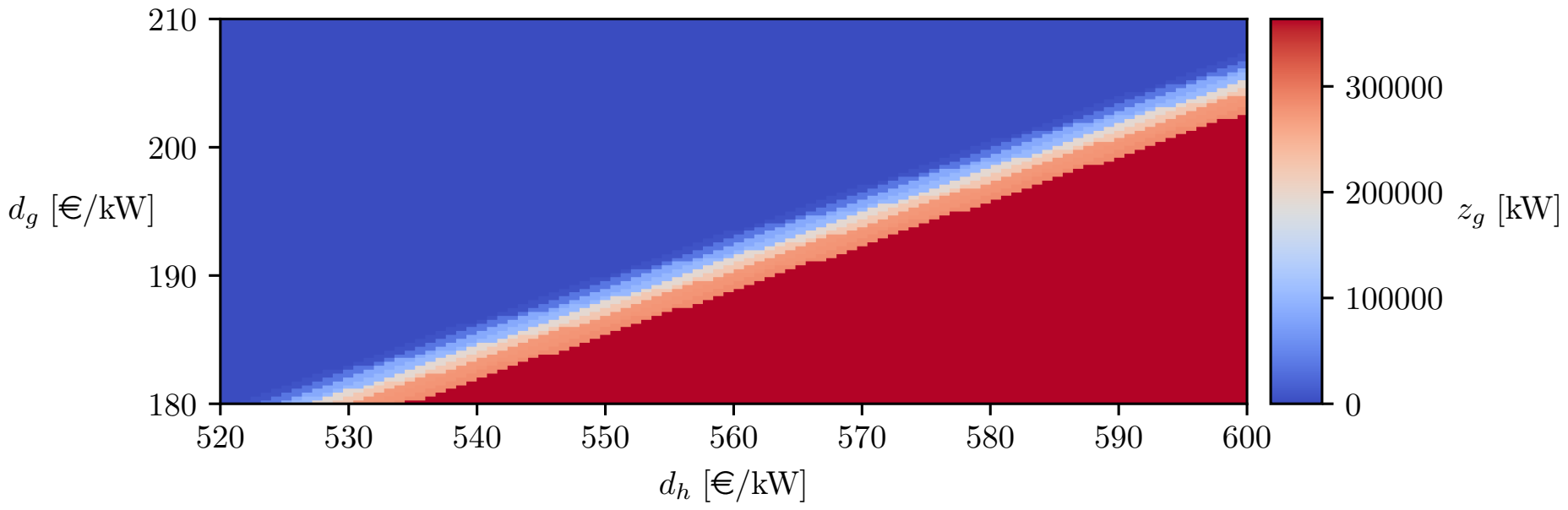
\begin{figure}[t]
  \centering
  \resizebox{\textwidth}{!}{
    \input{heatmap_grid.pgf}
  }
  \caption{Possible leader choices $(d_h, d_g)$ and the corresponding value of the gas boiler
    design variable $z_g$ in the computed optimal solution.}
  \label{fig:2Dgrid}
\end{figure}

A classical way of answering such a problem would be to solve the
follower problem using various cost functions. For one-dimensional
problems (only modifying one cost parameter) this can be done via
binary search under appropriate monotonicity assumptions. If the
number of leader variables increases, this approach becomes
computationally expensive.
For this rather simple case study, the computational effort is still limited since only two cost
parameters are allowed to change. Therefore, one can solve the generalized flow problem on a two-dimensional
cost grid and check whether the computed optimal solution satisfies the desired property
(not using the gas boiler).
The results of this process are illustrated in Figure~\ref{fig:2Dgrid}.
Here each point represents a cost vector $(d_h, d_g)$ used as objective coefficients in the follower
problem. The color of the cell represents the value of the design variable of the gas boiler.
The blue cells therefore correspond to solutions where the follower solution is contained in the desired set, i.e., a feasible leader choice.
Even though this grid evaluation technique is computationally tractable for this specific case study,
the computational effort increases exponentially with the number of leader variables.

\begin{figure}[t]
  \centering
  \begin{tikzpicture}

    \pgfmathsetmacro{\HPnominal}{600}
    \pgfmathsetmacro{\Bnominal}{180}

    \pgfmathsetmacro{\HP}{528.541-\HPnominal}
    \pgfmathsetmacro{\B}{204.755-\Bnominal}
    \pgfmathsetmacro{\BLx}{592.343-\HPnominal}
    \pgfmathsetmacro{\BLy}{202.103-\Bnominal}

    \pgfmathsetmacro{\Bilevelval}{23.391} 

    \pgfmathsetmacro{\HPminus}{100}
    \pgfmathsetmacro{\HPplus}{20}
    \pgfmathsetmacro{\Bminus}{10}
    \pgfmathsetmacro{\Bplus}{40}

    \pgfmathsetmacro{\xStart}{\HP - 0.2*(0-\HP)}
    \pgfmathsetmacro{\yStart}{0 - 0.2*(\B-0)}

    \pgfmathsetmacro{\xEnd}{\HP + 1.2*(0-\HP)}
    \pgfmathsetmacro{\yEnd}{0 + 1.2*(\B-0)}

    \begin{axis}[
      width=10cm,
      height=6cm,
      unit vector ratio=1 1, 
      scale only axis,
      xmin=-\HPminus-5,
      xmax=\HPplus+5,
      ymin=-\Bminus-5,
      ymax=\Bplus+5,
      axis lines=middle,
      axis line style={
        thick,
        -stealth
      },
      xtick={-100,-90,...,20},
      ytick={-10,0,...,40},
      xticklabels={
        500,510,520,530,540,550,560,570,580,590,600,610,620
      },
      yticklabels={
        170,180,190,200,210,220
      },
      tick label style={
        font=\scriptsize
      },
      yticklabel style={
        anchor=west 
      },
      xlabel={$d_h$},
      ylabel={$d_g$},
      xlabel style={
        anchor=west,
        text=black
      },
      ylabel style={
        anchor=south,
        text=black
      },
      enlargelimits=false,
      clip=false
      ]

      \filldraw[
      red
      ] (0,0) circle (1.5pt)
      node[above right] {$P_0$};

      \filldraw[
      blue
      ] (\HP,0)
      circle (2pt)
      node[above left] {$P_1$};

      \filldraw[
      blue
      ] (0,\B)
      circle (2pt)
      node[below right, yshift=4pt] {$P_2$};

      \draw[
      blue,
      thick
      ]
      (\xStart,\yStart)
      --
      (\xEnd,\yEnd)
      node[
      midway,
      above,
      sloped,
      font=\small
      ] {A boiler-free optimum exists.}
      node[
      pos=0.46,
      below,
      sloped,
      font=\small
      ] {Boiler in all optima.};

      \draw[
      red,
      thick
      ] (0, \Bilevelval) arc [start angle=90, end angle=180, radius=\Bilevelval];

      \filldraw[
      black
      ] (\BLx,\BLy)
      circle (2pt)
      node[above] {$P_3$};

    \end{axis}

  \end{tikzpicture}
  \caption{Illustration of one-dimensional vs.\ bilevel solutions. The point $P_0$
    describes the nominal cost parameters. The blue line separates the cost space into
    the part where every optimal solution uses the boiler and the part where
    a boiler-free optimum exists. The point $P_1$ (resp.\ $P_2$) describes the solution of the
    one-dimensional problem \eqref{opt:bilevel} modifying only the design cost of the
    heat pump (resp.\ boiler). The point $P_3$ represents the solution of the
    two-dimensional problem \eqref{opt:bilevel} modifying both investment costs using
    the $\ell_2$-norm. The red line illustrates the level set of $P_3$ w.r.t.\ the $\ell_2$-norm.}
  \label{fig:bilevel:l2}
\end{figure}
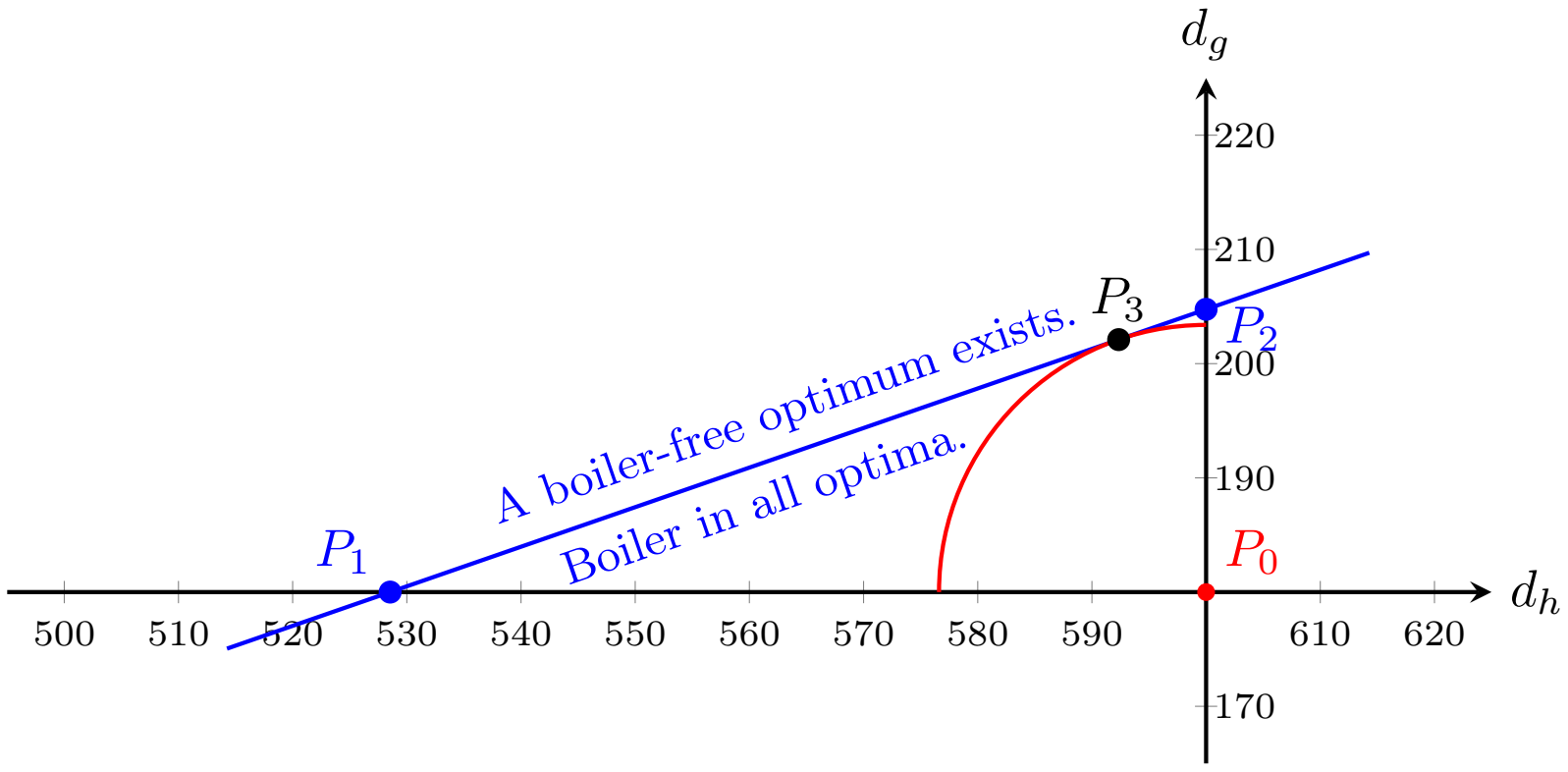

The bilevel problem~\eqref{opt:bilevel} offers an alternative solution method to this grid search.
As already mentioned, one can observe that an optimal solution corresponding to nominal
cost values $(d_h, d_g) = (600, 180)$ uses the gas boiler.
One possibility to make a boiler-free follower solution optimal would be to decrease the
heat pump investment cost $d_h$ such that the heat pump substitutes the gas boiler.
As a result, $d_h$ has to decrease by at least
\SI{71.459}{\text{\euro}\per\kilo\watt} to a total value of
\SI{528.541}{\text{\euro}\per\kilo\watt} when leaving every other cost parameter constant.
This value can be computed by solving~\eqref{opt:bilevel} on the one-dimensional leader space that only allows changes in $d_h$.
Alternatively, one could increase the gas boiler investment cost.
Restricting~\eqref{opt:bilevel} to modify only $d_g$,
we obtain computationally that the investment cost of the gas boiler has to be increased by
at least \SI{24.755}{\text{\euro}\per\kilo\watt} to a total value of
\SI{204.755}{\text{\euro}\per\kilo\watt} when leaving every other cost parameter constant.
In Figure~\ref{fig:bilevel:l2}, the nominal cost vector $(d_h, d_g) = (600, 180)$ is marked as $P_0$.
Further, the point $P_1 = (528.541, 180)$ refers to the solution of
the one-dimensional setting when only modifying the heat pump cost and
$P_2 = (600, 204.755)$ to the case when only modifying the gas boiler cost.
The bilevel problem~\eqref{opt:bilevel} with the above definitions computes minimal changes
in the investment costs of the heat pump and the gas boiler at the same time w.r.t.\ the
Euclidean norm such that an optimal solution is in the desired set.
Therefore, an optimal solution of the bilevel problem balances the two extreme solutions
mentioned before.
In Figure~\ref{fig:bilevel:l2} the point $P_3 = (592.343, 202.103)$ represents the optimal
solution for the two-dimensional bilevel problem.
The objective value is given by $\norm{(592.343, 202.103) - (600, 180)}_2 = 23.391$ and the
red circle around $(600, 180)$ illustrates the level set for this objective.
The figure illustrates that the bilevel problem chooses among all
feasible leader choices---allowing the follower to choose a desired
solution optimally---the one with the smallest perturbation w.r.t.\
the nominal costs.

\subsection{Random Graphs}

To compare the performance of the different single-level reformulations from Section~\ref{sec:slr}, we conduct a computational study on a collection of randomly generated graphs using a modification of the \textsf{GNETGEN}~\parencite{gnetgen} graph generator.
We generate generalized networks, using different parameters, and extend the networks by assigning every arc a random design variable, controlling the installed capacity of this arc.
For this purpose, we generate several instances of different sizes and topologies and evaluate the formulations on the different graph classes separately.
Every instance class is named $x\_y\_z$, where $x = \card{V}$, $y = \card{A}$, and $z = \card{Z}$ refer to the network sizes.
For every instance, the following network specifications hold:
All costs $c_a$ (resp.\ $d_i$) are chosen randomly from $[10, 100]$ (resp.\ $[100, 200]$); the same holds for the arc efficiencies $\mu_a$ and the range $[0.9, 1.0]$.
We generate 10 instances per instance class to reduce random effects and always consider average solving times.
An overview can be found in Table~\ref{tab:instances}.
The input and graph files are available at
\url{https://github.com/dopt-TUDa/GenFlowGraphs}. 

\begin{table}[t]
  \centering
  \caption{Generated instances with different numbers of nodes, arcs, and design variables.}
  \label{tab:instances}
  \setlength{\tabcolsep}{4.5pt} 
  \begin{tabular}{@{}lrrrrrrrrr@{}}
    \toprule
    Class & \#Inst. & $\card{V}$ & $\card{A}$ & $\card{Z}$ & $\card{V^+}$ & $\card{V^-}$ &
                                                                                           $\mu_a$ & $c_a$ & $d_{i}$ \\
    \midrule
    10\_20\_5   & 10 & 10 & 20 & 5 & 1 & 1 & [0.9, 1] & [10, 100] & [100, 200] \\
    10\_20\_10  & 10 & 10 & 20 & 10 & 1 & 1 & [0.9, 1] & [10, 100] & [100, 200] \\
    10\_30\_5   & 10 & 10 & 30 & 5 & 1 & 1 & [0.9, 1] & [10, 100] & [100, 200] \\
    10\_30\_10  & 10 & 10 & 30 & 10 & 1 & 1 & [0.9, 1] & [10, 100] & [100, 200] \\
    10\_50\_5   & 10 & 10 & 50 & 5 & 1 & 1 & [0.9, 1] & [10, 100] & [100, 200] \\
    10\_50\_10  & 10 & 10 & 50 & 10 & 1 & 1 & [0.9, 1] & [10, 100] & [100, 200] \\
    20\_30\_5   & 10 & 20 & 30 & 5 & 2 & 2 & [0.9, 1] & [10, 100] & [100, 200] \\
    20\_30\_10  & 10 & 20 & 30 & 10 & 2 & 2 & [0.9, 1] & [10, 100] & [100, 200] \\
    20\_50\_5   & 10 & 20 & 50 & 5 & 2 & 2 & [0.9, 1] & [10, 100] & [100, 200] \\
    20\_50\_10  & 10 & 20 & 50 & 10 & 2 & 2 & [0.9, 1] & [10, 100] & [100, 200] \\
    20\_100\_5  & 10 & 20 & 100 & 5 & 2 & 2 & [0.9, 1] & [10, 100] & [100, 200] \\
    20\_100\_10 & 10 & 20 & 100 & 10 & 2 & 2 & [0.9, 1] & [10, 100] & [100, 200] \\
    \bottomrule
  \end{tabular}
\end{table}

For each generated instance, we construct a bilevel
problem~\eqref{opt:bilevel} as follows.
Let $(\tilde{x}, \tilde{z})$ be an optimal solution for the nominal costs $(\tilde{c}, \tilde{d})$.
With the following definition of the desired set, we can find an optimal solution with a
\emph{significantly} different support. To this end, let $\delta \in (0, 1)$ and define:
\begin{equation} \label{follower:flowswitches}
  D = \Defset{(x, z)}
  { \lVert x_{\supp(\tilde{x})} \rVert_0 \le (1 - \delta) \, \lVert \tilde{x} \rVert_0}.
\end{equation}
Enforcing $(x, z) \in D$ as a constraint for the leader guarantees a
\emph{significantly} different follower solution in comparison to the
nominal solution $(\tilde{x}, \tilde{z})$ by restricting the follower
solution to a fraction of $1 - \delta$ of the previously used variables.
For the numerical results we use $\delta = 0.1$, allowing only \SI{90}{\percent} of the originally used variables in an optimal solution.

We consider two leader spaces,
\[
  \begin{aligned}
    C_1 \define \Defset{(c, d) }{ c = \tilde c,\; d \ge 0 }, \quad
    C_2 \define \Defset{(c, d)}{ c \ge 0,\; d \ge 0 },
  \end{aligned}
\]
where $C_1$ restricts the leader to changes in the investment costs $d$ only, with $\dim C_1 = \card{Z} \in \{5, 10\}$, while $C_2$ additionally allows changes to the operational costs $c$, with $\dim C_2 = \card{A} + \card{Z} \in [25, 110]$.
We report results for both leader spaces using the set $D$
from~\eqref{follower:flowswitches} and $p = 1$.

For all computations, we use a time limit of \SI{7200}{\second}.
Since high-quality heuristics tailored for the bilevel problem are
available independently of the single-level
reformulation~\parencite{Lefebvre2026}, we initialize each run with the
best known objective value obtained from a preliminary solve and
deactivate all primal heuristics.
Consequently, the presolver based on Lemma~\ref{lem:bounds:leader} is triggered exactly once, at the start of each run.
The initialization ensures comparability across formulations, improves reproducibility, and reduces random influence from \textsf{SCIP}'s built-in heuristics.
Results without this initialization are provided in Appendix~\ref{apx:origresults}, where the qualitative observations remain unchanged.
We compare the four single-level reformulations
\eqref{opt:bilevel:KKT}, \eqref{opt:bilevel:SD},
\eqref{opt:bilevel:value}, and (TP-KKT-SD), which contains both
complementarity and strong-duality constraints simultaneously.

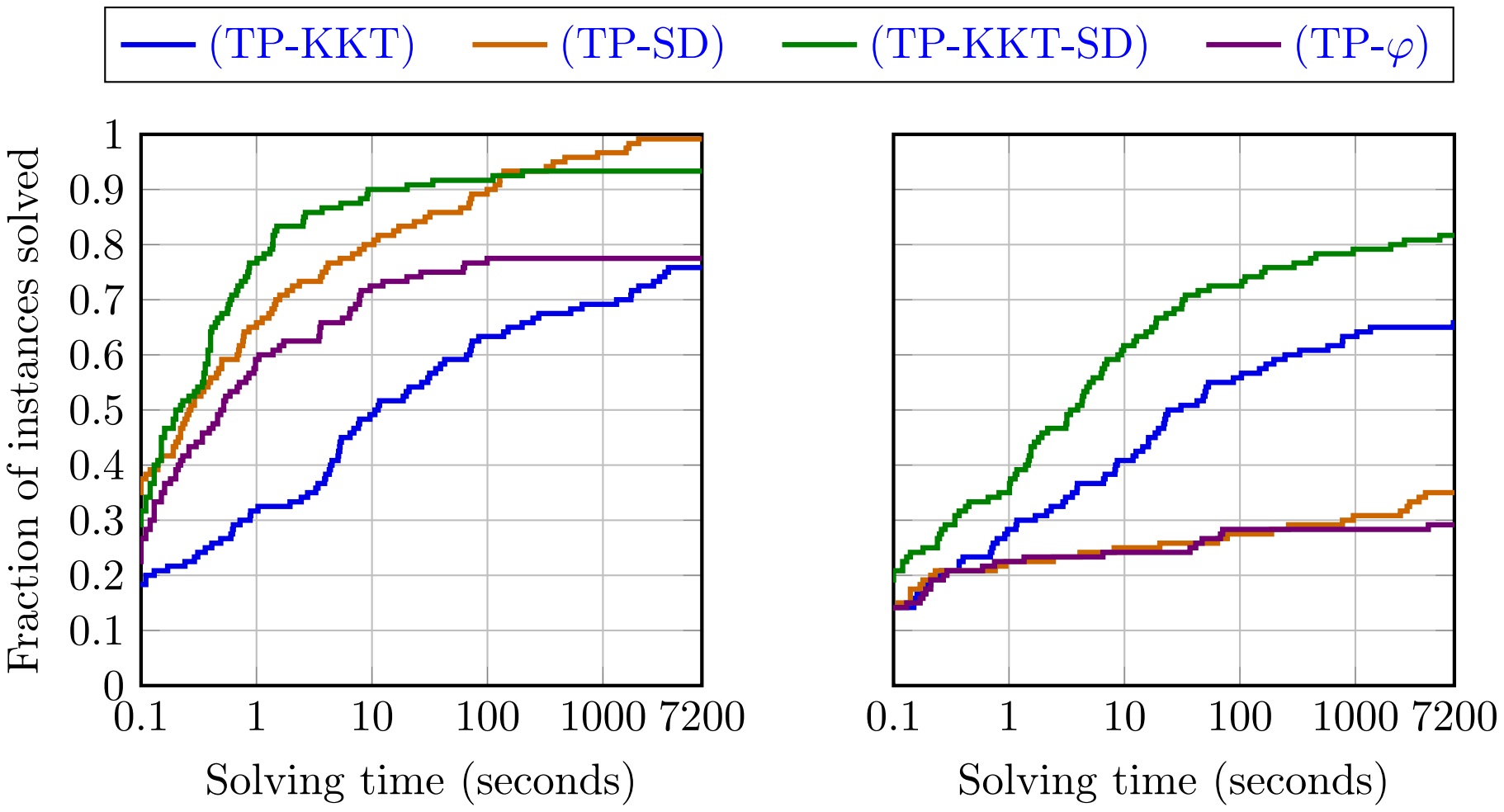
\begin{figure}
  \centering
  \ref{perflegend}

  \medskip
  \begin{subfigure}[t]{0.49\textwidth}
    \centering
    \begin{tikzpicture}
      \begin{axis}[
        width=.98\linewidth, 
        height=6cm,
        xlabel={Solving time (seconds)},
        ylabel={Fraction of instances solved},
        xmin=0.1,
        xmax=\timelimit,
        ymin=0,
        ymax=1,
        xmode=log,
        log ticks with fixed point={1000 sep={}},
        xtick={0.1, 1, 10, 100, 1000, 7200},
        ytick={0,0.1,...,1},
        grid=major,
        legend to name=perflegend,
        legend columns=4,
        legend style={/tikz/every even column/.append style={column sep=1em}},
        legend cell align=left,
        thick,
        cycle list name=mycolors,
        ]
        \addcumulativeplot{bilevel_kkt_sos1}{\eqref{opt:bilevel:KKT}}{\alldesigntable}
        \addcumulativeplot{bilevel_sd_nlp}{\eqref{opt:bilevel:SD}}{\alldesigntable}
        \addcumulativeplot{bilevel_kkt_sd}{(TP-KKT-SD)}{\alldesigntable}
        \addcumulativeplot{bilevel_value}{\eqref{opt:bilevel:value}}{\alldesigntable}
      \end{axis}
    \end{tikzpicture}
    \caption{Leader set $C_1$.}
    \label{fig:performance:alldesign}
  \end{subfigure}%
  \hfill
  \begin{subfigure}[t]{0.49\textwidth}
    \centering
    \begin{tikzpicture}
      \begin{axis}[
        width=.98\linewidth, 
        height=6cm,
        xlabel={Solving time (seconds)},
        xmin=0.1,
        xmax=\timelimit,
        ymin=0,
        ymax=1,
        xmode=log,
        log ticks with fixed point={1000 sep={}},
        xtick={0.1, 1, 10, 100, 1000, 7200},
        ytick={0,0.1,...,1},
        yticklabels={},
        grid=major,
        legend to name=perflegenddummy,
        thick,
        cycle list name=mycolors,
        ]
        \addcumulativeplot{bilevel_kkt_sos1}{\eqref{opt:bilevel:KKT}}{\allcosttable}
        \addcumulativeplot{bilevel_sd_nlp}{\eqref{opt:bilevel:SD}}{\allcosttable}
        \addcumulativeplot{bilevel_kkt_sd}{(TP-KKT-SD)}{\allcosttable}
        \addcumulativeplot{bilevel_value}{\eqref{opt:bilevel:value}}{\allcosttable}
      \end{axis}
    \end{tikzpicture}
    \caption{Leader set $C_2$.}
    \label{fig:performance:allcost}
  \end{subfigure}
  \caption{Performance diagrams on randomly generated instances with $D$
    as defined in~\eqref{follower:flowswitches} and $p = 1$; the horizontal axis is logarithmic.}
  \label{fig:performance}
\end{figure}

Tables~\ref{tab:results:alldesign} and~\ref{tab:results:allcost} present the
number of solved instances (\#sol.), the average number of branch-and-bound nodes
(\#nodes), and average solving time (time) per instance class, where unsolved
instances are counted with the time limit.
Figure~\ref{fig:performance} shows the corresponding performance profiles.

\begin{table}
  \centering
  \rotatebox{270}{%
    \begin{minipage}{0.95\textheight}
      \centering
      \caption{Numerical results on randomly generated instances using $C_1$, $D$ as defined in \eqref{follower:flowswitches}, and $p = 1$.}
      \label{tab:results:alldesign}
      \setlength{\tabcolsep}{3.8pt} 
      \begin{tabular}{@{}lrrrrrrrrrrrr@{}}
        \toprule
        & \multicolumn{3}{c}{\eqref{opt:bilevel:KKT}} &
                                                        \multicolumn{3}{c}{\eqref{opt:bilevel:SD}} &
                                                                                                     \multicolumn{3}{c}{(TP-KKT-SD)} &
                                                                                                                                       \multicolumn{3}{c}{\eqref{opt:bilevel:value}} \\
        \cmidrule(lr){2-4}\cmidrule(lr){5-7}\cmidrule(lr){8-10}\cmidrule(l){11-13}
        Inst.\ & \#sol.\ & \#nodes & time (s) & \#sol.\ & \#nodes & time (s) & \#sol.\ & \#nodes & time (s) & \#sol.\ & \#nodes & time (s) \\
        \midrule
        10\_20\_5    &       10 &   1289.8 &     0.34 &       10 &   3931.4 &     1.90 &       10 &    163.3 &     0.12 &        9 &  44688.9 &   722.44 \\
        10\_20\_10   &       10 &    864.0 &     0.28 &       10 &    574.0 &     0.37 &       10 &    440.0 &     0.23 &        5 &   2499.4 &  3600.07 \\
        10\_30\_5    &       10 &  128898.5 &    29.74 &       10 &   9967.6 &     7.89 &       10 &    503.9 &     0.26 &        8 &   2496.8 &  1440.45 \\
        10\_30\_10   &       10 &  229302.3 &    57.47 &       10 &   5560.4 &     3.72 &       10 &   2040.2 &     0.97 &        7 &  17580.8 &  2166.58 \\
        10\_50\_5    &        6 &  4263712.0 &  3391.47 &       10 &    234.1 &     0.20 &       10 &    945.9 &     0.50 &       10 &    300.9 &     0.25 \\
        10\_50\_10   &        6 &  8846286.8 &  3268.34 &       10 &  44542.9 &    47.04 &       10 &   4271.7 &     2.22 &       10 &    248.0 &     0.22 \\
        20\_30\_5    &       10 &  22576.7 &     6.13 &       10 &   2771.5 &     1.74 &       10 &   1209.6 &     0.61 &        5 &  60880.3 &  3600.96 \\
        20\_30\_10   &       10 &  142460.1 &    38.02 &       10 &  342406.8 &   293.86 &       10 &   1021.8 &     0.58 &        5 &  447286.0 &  3608.07 \\
        20\_50\_5    &        5 &  9898052.1 &  4009.93 &       10 &  47907.7 &    36.10 &       10 &  48525.6 &    32.44 &        9 &   4739.9 &   722.02 \\
        20\_50\_10   &        2 &  7160752.1 &  5760.02 &        9 &  1171500.9 &  1113.12 &        7 &   6129.1 &  2165.46 &        7 &  1214168.1 &  2164.48 \\
        20\_100\_5   &        9 &  6444328.8 &  1380.54 &       10 &    541.3 &     0.53 &        8 &  6936597.0 &  1441.05 &       10 &   1269.7 &     0.94 \\
        20\_100\_10  &        3 &  23913173.6 &  5225.77 &       10 &  58144.9 &    59.93 &        7 &  6502069.1 &  2160.81 &        8 &  42426.5 &  1451.42 \\
        \midrule
        Average    &      7.6 &  5087641.4 &  1930.67 &      9.9 &  140673.6 &   130.53 &      9.3 &  1125326.4 &   483.77 &      7.8 &  153215.4 &  1623.16 \\
        \bottomrule
      \end{tabular}
    \end{minipage}
  }
\end{table}
\begin{table}
  \centering
  \rotatebox{270}{%
    \begin{minipage}{0.95\textheight}
      \centering
      \caption{Numerical results on randomly generated instances using $C_2$, $D$ as defined in \eqref{follower:flowswitches}, and $p = 1$.}
      \label{tab:results:allcost}
      \setlength{\tabcolsep}{3.8pt} 
      \begin{tabular}{@{}lrrrrrrrrrrrr@{}}
        \toprule
        & \multicolumn{3}{c}{\eqref{opt:bilevel:KKT}} &
                                                        \multicolumn{3}{c}{\eqref{opt:bilevel:SD}} &
                                                                                                     \multicolumn{3}{c}{(TP-KKT-SD)} &
                                                                                                                                       \multicolumn{3}{c}{\eqref{opt:bilevel:value}} \\
        \cmidrule(lr){2-4}\cmidrule(lr){5-7}\cmidrule(lr){8-10}\cmidrule(l){11-13}
        Inst.\ & \#sol.\ & \#nodes & time (s) & \#sol.\ & \#nodes & time (s) & \#sol.\ & \#nodes & time (s) & \#sol.\ & \#nodes & time (s) \\
        \midrule
        10\_20\_5    &       10 &   2093.3 &     0.75 &        3 &  4840118.9 &  5040.27 &       10 &   1555.4 &     0.84 &        3 &  216173.8 &  5043.71 \\
        10\_20\_10   &       10 &   1266.7 &     0.55 &        4 &  4076346.0 &  4609.04 &       10 &   4752.5 &     2.76 &        2 &  2224973.3 &  5767.49 \\
        10\_30\_5    &       10 &  358701.1 &   191.44 &        2 &  6068406.9 &  6123.76 &       10 &  126746.9 &    82.62 &        1 &  2458456.5 &  6487.12 \\
        10\_30\_10   &        9 &  974276.0 &   899.79 &        4 &  3197803.1 &  4338.86 &        9 &  384201.4 &   739.77 &        4 &  188485.1 &  4324.77 \\
        10\_50\_5    &        2 &  11414989.0 &  5894.89 &        4 &  4868649.6 &  4565.48 &        8 &  1896748.3 &  1699.72 &        3 &  715699.9 &  5040.17 \\
        10\_50\_10   &        4 &  14591361.3 &  4320.45 &        6 &  2386596.7 &  2880.11 &        7 &  6897377.6 &  2161.07 &        6 &  1428007.2 &  2880.11 \\
        20\_30\_5    &       10 &  33732.3 &    14.03 &        3 &  5860596.8 &  5739.04 &       10 &  92919.1 &   102.74 &        1 &  1386469.1 &  6485.10 \\
        20\_30\_10   &       10 &  124954.9 &    49.43 &        0 &  6918968.6 &  7200.03 &       10 &  17599.4 &    13.40 &        0 &  2073466.0 &  7200.01 \\
        20\_50\_5    &        4 &  12311778.3 &  4378.46 &        4 &  3857934.4 &  4416.02 &        6 &  12823366.8 &  3419.53 &        4 &  991456.0 &  4320.98 \\
        20\_50\_10   &        2 &  31725400.1 &  5768.24 &        2 &  5141785.0 &  5760.03 &        4 &  28710963.3 &  4341.04 &        2 &  2916686.1 &  5760.04 \\
        20\_100\_5   &        6 &  7969654.8 &  2884.89 &        7 &  1658801.4 &  2161.25 &        8 &  740437.7 &  1706.20 &        7 &  1427502.0 &  2167.46 \\
        20\_100\_10  &        2 &  18241479.3 &  6467.46 &        3 &  2976879.7 &  5143.62 &        6 &  5377714.0 &  2894.30 &        2 &  3965513.5 &  6188.11 \\
        \midrule
        Average    &      6.6 &  8145807.3 &  2572.53 &      3.5 &  4321073.9 &  4831.46 &      8.2 &  4756198.5 &  1430.33 &      2.9 &  1666074.0 &  5138.76 \\
        \bottomrule
      \end{tabular}
    \end{minipage}
  }
\end{table}

First, we consider the results for the leader space~$C_1$, which only allows
changes in the design costs; see Table~\ref{tab:results:alldesign} and
Figure~\ref{fig:performance:alldesign}.
Here, the single-level formulations containing the strong-duality constraint
(\eqref{opt:bilevel:SD} and (TP-KKT-SD)) perform better than those without it.
This is reflected in the share of solved instances
(\eqref{opt:bilevel:KKT}: \SI{76}{\percent}, \eqref{opt:bilevel:value}: \SI{78}{\percent} vs.\
\eqref{opt:bilevel:SD}: \SI{99}{\percent}, (TP-KKT-SD): \SI{93}{\percent}) and in the average running
times per instance
(\eqref{opt:bilevel:KKT}: \SI{1930.67}{\second}, \eqref{opt:bilevel:value}:
\SI{1623.16}{\second} vs.\ \eqref{opt:bilevel:SD}: \SI{130.53}{\second},
(TP-KKT-SD): \SI{483.77}{\second}).
Comparing \eqref{opt:bilevel:SD} and (TP-KKT-SD) directly, we observe that the
latter is mostly faster on the easier instances, with very short solving times
(below \SI{3}{\second}) on 8 out of 12 instance classes.
However, the strong-duality formulation solves more of the hardest
instances: (TP-KKT-SD) runs into the time limit on 8 instances, compared to only~1 for
\eqref{opt:bilevel:SD}.
The value-function reformulation is mostly faster than the KKT reformulation on
easier instances, but solves hardly any instance that requires more than
\SI{100}{\second}.

Next, we consider the results for the leader space~$C_2$, which allows changes
in both operational and design costs; see Table~\ref{tab:results:allcost} and
Figure~\ref{fig:performance:allcost}.
In this setting, the single-level formulations containing the complementarity
constraints perform much better than the others.
Again, this is reflected in the share of solved instances
(\eqref{opt:bilevel:SD}: \SI{35}{\percent}, \eqref{opt:bilevel:value}: \SI{29}{\percent} vs.\
\eqref{opt:bilevel:KKT}: \SI{66}{\percent}, (TP-KKT-SD): \SI{82}{\percent}) and in the average running
times per instance
(\eqref{opt:bilevel:SD}: \SI{4831.46}{\second}, \eqref{opt:bilevel:value}:
\SI{5138.76}{\second} vs.\ \eqref{opt:bilevel:KKT}: \SI{2572.53}{\second},
(TP-KKT-SD): \SI{1430.33}{\second}).
On these higher-dimensional instances, the formulation
(TP-KKT-SD) with both complementarity and strong-duality constraints solves the
largest number of instances in the shortest time.
The strong-duality and value-function reformulations are not competitive in this
setting.

Overall, the computational experiments allow the following observations:
\begin{enumerate}[itemsep=0pt, leftmargin=4ex, topsep=0pt]
\item[(i)] The formulation (TP-KKT-SD) performs best overall. In particular,
  combining both characterizations of follower optimality compensates for the
  weaknesses of the formulations~\eqref{opt:bilevel:KKT}
  and~\eqref{opt:bilevel:SD}.
\item[(ii)] The strong-duality formulation~\eqref{opt:bilevel:SD} performs very
  well for a lower-dimensional leader space---arguably better than
  (TP-KKT-SD)---but poorly on higher-dimensional ones.
\item[(iii)] The complementarity formulation~\eqref{opt:bilevel:KKT}, on the other
  hand, shows stronger results than~\eqref{opt:bilevel:SD} for
  higher-dimensional leader spaces. In general, its performance appears to be
  more robust across the different instance classes.
\item[(iv)] The value-function formulation~\eqref{opt:bilevel:value} performs well
  on easier instances with a lower-dimensional leader space, but scales poorly
  to harder instances or higher-dimensional leader spaces.
\end{enumerate}


%% file: heatmap_grid.pgf
\begingroup%
\makeatletter%
\begin{pgfpicture}%
\pgfpathrectangle{\pgfpointorigin}{\pgfqpoint{6.775064in}{2.288349in}}%
\pgfusepath{use as bounding box, clip}%
\begin{pgfscope}%
\pgfsetbuttcap%
\pgfsetmiterjoin%
\definecolor{currentfill}{rgb}{1.000000,1.000000,1.000000}%
\pgfsetfillcolor{currentfill}%
\pgfsetlinewidth{0.000000pt}%
\definecolor{currentstroke}{rgb}{1.000000,1.000000,1.000000}%
\pgfsetstrokecolor{currentstroke}%
\pgfsetdash{}{0pt}%
\pgfpathmoveto{\pgfqpoint{0.000000in}{0.000000in}}%
\pgfpathlineto{\pgfqpoint{6.775064in}{0.000000in}}%
\pgfpathlineto{\pgfqpoint{6.775064in}{2.288349in}}%
\pgfpathlineto{\pgfqpoint{0.000000in}{2.288349in}}%
\pgfpathlineto{\pgfqpoint{0.000000in}{0.000000in}}%
\pgfpathclose%
\pgfusepath{fill}%
\end{pgfscope}%
\begin{pgfscope}%
\pgfsetbuttcap%
\pgfsetmiterjoin%
\definecolor{currentfill}{rgb}{1.000000,1.000000,1.000000}%
\pgfsetfillcolor{currentfill}%
\pgfsetlinewidth{0.000000pt}%
\definecolor{currentstroke}{rgb}{0.000000,0.000000,0.000000}%
\pgfsetstrokecolor{currentstroke}%
\pgfsetstrokeopacity{0.000000}%
\pgfsetdash{}{0pt}%
\pgfpathmoveto{\pgfqpoint{1.002897in}{0.515123in}}%
\pgfpathlineto{\pgfqpoint{5.336231in}{0.515123in}}%
\pgfpathlineto{\pgfqpoint{5.336231in}{2.140123in}}%
\pgfpathlineto{\pgfqpoint{1.002897in}{2.140123in}}%
\pgfpathlineto{\pgfqpoint{1.002897in}{0.515123in}}%
\pgfpathclose%
\pgfusepath{fill}%
\end{pgfscope}%
\begin{pgfscope}%
\pgfpathrectangle{\pgfqpoint{1.002897in}{0.515123in}}{\pgfqpoint{4.333333in}{1.625000in}}%
\pgfusepath{clip}%
\pgfsys@transformshift{1.002897in}{0.515123in}%
\pgftext[left,bottom]{\includegraphics[interpolate=true,width=4.333333in,height=1.626667in]{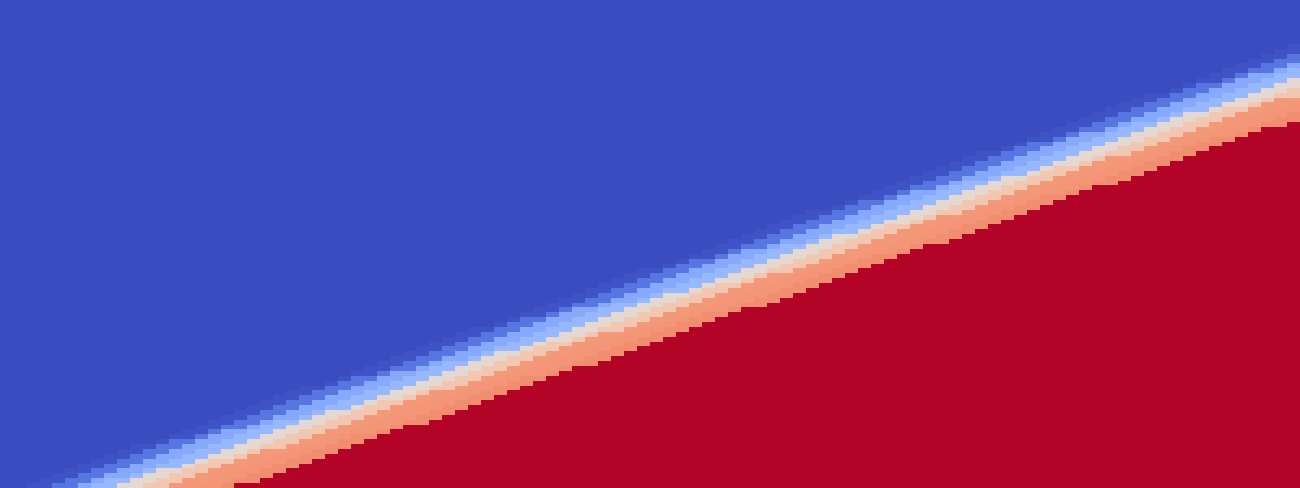}}%
\end{pgfscope}%
\begin{pgfscope}%
\pgfsetbuttcap%
\pgfsetroundjoin%
\definecolor{currentfill}{rgb}{0.000000,0.000000,0.000000}%
\pgfsetfillcolor{currentfill}%
\pgfsetlinewidth{0.803000pt}%
\definecolor{currentstroke}{rgb}{0.000000,0.000000,0.000000}%
\pgfsetstrokecolor{currentstroke}%
\pgfsetdash{}{0pt}%
\pgfsys@defobject{currentmarker}{\pgfqpoint{0.000000in}{-0.048611in}}{\pgfqpoint{0.000000in}{0.000000in}}{%
\pgfpathmoveto{\pgfqpoint{0.000000in}{0.000000in}}%
\pgfpathlineto{\pgfqpoint{0.000000in}{-0.048611in}}%
\pgfusepath{stroke,fill}%
}%
\begin{pgfscope}%
\pgfsys@transformshift{1.002897in}{0.515123in}%
\pgfsys@useobject{currentmarker}{}%
\end{pgfscope}%
\end{pgfscope}%
\begin{pgfscope}%
\definecolor{textcolor}{rgb}{0.000000,0.000000,0.000000}%
\pgfsetstrokecolor{textcolor}%
\pgfsetfillcolor{textcolor}%
\pgftext[x=1.002897in,y=0.417901in,,top]{\color{textcolor}{\rmfamily\fontsize{10.000000}{12.000000}\selectfont\catcode`\^=\active\def^{\ifmmode\sp\else\^{}\fi}\catcode`\%=\active\def
\end{pgfscope}%
\begin{pgfscope}%
\pgfsetbuttcap%
\pgfsetroundjoin%
\definecolor{currentfill}{rgb}{0.000000,0.000000,0.000000}%
\pgfsetfillcolor{currentfill}%
\pgfsetlinewidth{0.803000pt}%
\definecolor{currentstroke}{rgb}{0.000000,0.000000,0.000000}%
\pgfsetstrokecolor{currentstroke}%
\pgfsetdash{}{0pt}%
\pgfsys@defobject{currentmarker}{\pgfqpoint{0.000000in}{-0.048611in}}{\pgfqpoint{0.000000in}{0.000000in}}{%
\pgfpathmoveto{\pgfqpoint{0.000000in}{0.000000in}}%
\pgfpathlineto{\pgfqpoint{0.000000in}{-0.048611in}}%
\pgfusepath{stroke,fill}%
}%
\begin{pgfscope}%
\pgfsys@transformshift{1.544564in}{0.515123in}%
\pgfsys@useobject{currentmarker}{}%
\end{pgfscope}%
\end{pgfscope}%
\begin{pgfscope}%
\definecolor{textcolor}{rgb}{0.000000,0.000000,0.000000}%
\pgfsetstrokecolor{textcolor}%
\pgfsetfillcolor{textcolor}%
\pgftext[x=1.544564in,y=0.417901in,,top]{\color{textcolor}{\rmfamily\fontsize{10.000000}{12.000000}\selectfont\catcode`\^=\active\def^{\ifmmode\sp\else\^{}\fi}\catcode`\%=\active\def
\end{pgfscope}%
\begin{pgfscope}%
\pgfsetbuttcap%
\pgfsetroundjoin%
\definecolor{currentfill}{rgb}{0.000000,0.000000,0.000000}%
\pgfsetfillcolor{currentfill}%
\pgfsetlinewidth{0.803000pt}%
\definecolor{currentstroke}{rgb}{0.000000,0.000000,0.000000}%
\pgfsetstrokecolor{currentstroke}%
\pgfsetdash{}{0pt}%
\pgfsys@defobject{currentmarker}{\pgfqpoint{0.000000in}{-0.048611in}}{\pgfqpoint{0.000000in}{0.000000in}}{%
\pgfpathmoveto{\pgfqpoint{0.000000in}{0.000000in}}%
\pgfpathlineto{\pgfqpoint{0.000000in}{-0.048611in}}%
\pgfusepath{stroke,fill}%
}%
\begin{pgfscope}%
\pgfsys@transformshift{2.086231in}{0.515123in}%
\pgfsys@useobject{currentmarker}{}%
\end{pgfscope}%
\end{pgfscope}%
\begin{pgfscope}%
\definecolor{textcolor}{rgb}{0.000000,0.000000,0.000000}%
\pgfsetstrokecolor{textcolor}%
\pgfsetfillcolor{textcolor}%
\pgftext[x=2.086231in,y=0.417901in,,top]{\color{textcolor}{\rmfamily\fontsize{10.000000}{12.000000}\selectfont\catcode`\^=\active\def^{\ifmmode\sp\else\^{}\fi}\catcode`\%=\active\def
\end{pgfscope}%
\begin{pgfscope}%
\pgfsetbuttcap%
\pgfsetroundjoin%
\definecolor{currentfill}{rgb}{0.000000,0.000000,0.000000}%
\pgfsetfillcolor{currentfill}%
\pgfsetlinewidth{0.803000pt}%
\definecolor{currentstroke}{rgb}{0.000000,0.000000,0.000000}%
\pgfsetstrokecolor{currentstroke}%
\pgfsetdash{}{0pt}%
\pgfsys@defobject{currentmarker}{\pgfqpoint{0.000000in}{-0.048611in}}{\pgfqpoint{0.000000in}{0.000000in}}{%
\pgfpathmoveto{\pgfqpoint{0.000000in}{0.000000in}}%
\pgfpathlineto{\pgfqpoint{0.000000in}{-0.048611in}}%
\pgfusepath{stroke,fill}%
}%
\begin{pgfscope}%
\pgfsys@transformshift{2.627897in}{0.515123in}%
\pgfsys@useobject{currentmarker}{}%
\end{pgfscope}%
\end{pgfscope}%
\begin{pgfscope}%
\definecolor{textcolor}{rgb}{0.000000,0.000000,0.000000}%
\pgfsetstrokecolor{textcolor}%
\pgfsetfillcolor{textcolor}%
\pgftext[x=2.627897in,y=0.417901in,,top]{\color{textcolor}{\rmfamily\fontsize{10.000000}{12.000000}\selectfont\catcode`\^=\active\def^{\ifmmode\sp\else\^{}\fi}\catcode`\%=\active\def
\end{pgfscope}%
\begin{pgfscope}%
\pgfsetbuttcap%
\pgfsetroundjoin%
\definecolor{currentfill}{rgb}{0.000000,0.000000,0.000000}%
\pgfsetfillcolor{currentfill}%
\pgfsetlinewidth{0.803000pt}%
\definecolor{currentstroke}{rgb}{0.000000,0.000000,0.000000}%
\pgfsetstrokecolor{currentstroke}%
\pgfsetdash{}{0pt}%
\pgfsys@defobject{currentmarker}{\pgfqpoint{0.000000in}{-0.048611in}}{\pgfqpoint{0.000000in}{0.000000in}}{%
\pgfpathmoveto{\pgfqpoint{0.000000in}{0.000000in}}%
\pgfpathlineto{\pgfqpoint{0.000000in}{-0.048611in}}%
\pgfusepath{stroke,fill}%
}%
\begin{pgfscope}%
\pgfsys@transformshift{3.169564in}{0.515123in}%
\pgfsys@useobject{currentmarker}{}%
\end{pgfscope}%
\end{pgfscope}%
\begin{pgfscope}%
\definecolor{textcolor}{rgb}{0.000000,0.000000,0.000000}%
\pgfsetstrokecolor{textcolor}%
\pgfsetfillcolor{textcolor}%
\pgftext[x=3.169564in,y=0.417901in,,top]{\color{textcolor}{\rmfamily\fontsize{10.000000}{12.000000}\selectfont\catcode`\^=\active\def^{\ifmmode\sp\else\^{}\fi}\catcode`\%=\active\def
\end{pgfscope}%
\begin{pgfscope}%
\pgfsetbuttcap%
\pgfsetroundjoin%
\definecolor{currentfill}{rgb}{0.000000,0.000000,0.000000}%
\pgfsetfillcolor{currentfill}%
\pgfsetlinewidth{0.803000pt}%
\definecolor{currentstroke}{rgb}{0.000000,0.000000,0.000000}%
\pgfsetstrokecolor{currentstroke}%
\pgfsetdash{}{0pt}%
\pgfsys@defobject{currentmarker}{\pgfqpoint{0.000000in}{-0.048611in}}{\pgfqpoint{0.000000in}{0.000000in}}{%
\pgfpathmoveto{\pgfqpoint{0.000000in}{0.000000in}}%
\pgfpathlineto{\pgfqpoint{0.000000in}{-0.048611in}}%
\pgfusepath{stroke,fill}%
}%
\begin{pgfscope}%
\pgfsys@transformshift{3.711231in}{0.515123in}%
\pgfsys@useobject{currentmarker}{}%
\end{pgfscope}%
\end{pgfscope}%
\begin{pgfscope}%
\definecolor{textcolor}{rgb}{0.000000,0.000000,0.000000}%
\pgfsetstrokecolor{textcolor}%
\pgfsetfillcolor{textcolor}%
\pgftext[x=3.711231in,y=0.417901in,,top]{\color{textcolor}{\rmfamily\fontsize{10.000000}{12.000000}\selectfont\catcode`\^=\active\def^{\ifmmode\sp\else\^{}\fi}\catcode`\%=\active\def
\end{pgfscope}%
\begin{pgfscope}%
\pgfsetbuttcap%
\pgfsetroundjoin%
\definecolor{currentfill}{rgb}{0.000000,0.000000,0.000000}%
\pgfsetfillcolor{currentfill}%
\pgfsetlinewidth{0.803000pt}%
\definecolor{currentstroke}{rgb}{0.000000,0.000000,0.000000}%
\pgfsetstrokecolor{currentstroke}%
\pgfsetdash{}{0pt}%
\pgfsys@defobject{currentmarker}{\pgfqpoint{0.000000in}{-0.048611in}}{\pgfqpoint{0.000000in}{0.000000in}}{%
\pgfpathmoveto{\pgfqpoint{0.000000in}{0.000000in}}%
\pgfpathlineto{\pgfqpoint{0.000000in}{-0.048611in}}%
\pgfusepath{stroke,fill}%
}%
\begin{pgfscope}%
\pgfsys@transformshift{4.252897in}{0.515123in}%
\pgfsys@useobject{currentmarker}{}%
\end{pgfscope}%
\end{pgfscope}%
\begin{pgfscope}%
\definecolor{textcolor}{rgb}{0.000000,0.000000,0.000000}%
\pgfsetstrokecolor{textcolor}%
\pgfsetfillcolor{textcolor}%
\pgftext[x=4.252897in,y=0.417901in,,top]{\color{textcolor}{\rmfamily\fontsize{10.000000}{12.000000}\selectfont\catcode`\^=\active\def^{\ifmmode\sp\else\^{}\fi}\catcode`\%=\active\def
\end{pgfscope}%
\begin{pgfscope}%
\pgfsetbuttcap%
\pgfsetroundjoin%
\definecolor{currentfill}{rgb}{0.000000,0.000000,0.000000}%
\pgfsetfillcolor{currentfill}%
\pgfsetlinewidth{0.803000pt}%
\definecolor{currentstroke}{rgb}{0.000000,0.000000,0.000000}%
\pgfsetstrokecolor{currentstroke}%
\pgfsetdash{}{0pt}%
\pgfsys@defobject{currentmarker}{\pgfqpoint{0.000000in}{-0.048611in}}{\pgfqpoint{0.000000in}{0.000000in}}{%
\pgfpathmoveto{\pgfqpoint{0.000000in}{0.000000in}}%
\pgfpathlineto{\pgfqpoint{0.000000in}{-0.048611in}}%
\pgfusepath{stroke,fill}%
}%
\begin{pgfscope}%
\pgfsys@transformshift{4.794564in}{0.515123in}%
\pgfsys@useobject{currentmarker}{}%
\end{pgfscope}%
\end{pgfscope}%
\begin{pgfscope}%
\definecolor{textcolor}{rgb}{0.000000,0.000000,0.000000}%
\pgfsetstrokecolor{textcolor}%
\pgfsetfillcolor{textcolor}%
\pgftext[x=4.794564in,y=0.417901in,,top]{\color{textcolor}{\rmfamily\fontsize{10.000000}{12.000000}\selectfont\catcode`\^=\active\def^{\ifmmode\sp\else\^{}\fi}\catcode`\%=\active\def
\end{pgfscope}%
\begin{pgfscope}%
\pgfsetbuttcap%
\pgfsetroundjoin%
\definecolor{currentfill}{rgb}{0.000000,0.000000,0.000000}%
\pgfsetfillcolor{currentfill}%
\pgfsetlinewidth{0.803000pt}%
\definecolor{currentstroke}{rgb}{0.000000,0.000000,0.000000}%
\pgfsetstrokecolor{currentstroke}%
\pgfsetdash{}{0pt}%
\pgfsys@defobject{currentmarker}{\pgfqpoint{0.000000in}{-0.048611in}}{\pgfqpoint{0.000000in}{0.000000in}}{%
\pgfpathmoveto{\pgfqpoint{0.000000in}{0.000000in}}%
\pgfpathlineto{\pgfqpoint{0.000000in}{-0.048611in}}%
\pgfusepath{stroke,fill}%
}%
\begin{pgfscope}%
\pgfsys@transformshift{5.336231in}{0.515123in}%
\pgfsys@useobject{currentmarker}{}%
\end{pgfscope}%
\end{pgfscope}%
\begin{pgfscope}%
\definecolor{textcolor}{rgb}{0.000000,0.000000,0.000000}%
\pgfsetstrokecolor{textcolor}%
\pgfsetfillcolor{textcolor}%
\pgftext[x=5.336231in,y=0.417901in,,top]{\color{textcolor}{\rmfamily\fontsize{10.000000}{12.000000}\selectfont\catcode`\^=\active\def^{\ifmmode\sp\else\^{}\fi}\catcode`\%=\active\def
\end{pgfscope}%
\begin{pgfscope}%
\definecolor{textcolor}{rgb}{0.000000,0.000000,0.000000}%
\pgfsetstrokecolor{textcolor}%
\pgfsetfillcolor{textcolor}%
\pgftext[x=3.169564in,y=0.238889in,,top]{\color{textcolor}{\rmfamily\fontsize{10.000000}{12.000000}\selectfont\catcode`\^=\active\def^{\ifmmode\sp\else\^{}\fi}\catcode`\%=\active\def
\end{pgfscope}%
\begin{pgfscope}%
\pgfsetbuttcap%
\pgfsetroundjoin%
\definecolor{currentfill}{rgb}{0.000000,0.000000,0.000000}%
\pgfsetfillcolor{currentfill}%
\pgfsetlinewidth{0.803000pt}%
\definecolor{currentstroke}{rgb}{0.000000,0.000000,0.000000}%
\pgfsetstrokecolor{currentstroke}%
\pgfsetdash{}{0pt}%
\pgfsys@defobject{currentmarker}{\pgfqpoint{-0.048611in}{0.000000in}}{\pgfqpoint{-0.000000in}{0.000000in}}{%
\pgfpathmoveto{\pgfqpoint{-0.000000in}{0.000000in}}%
\pgfpathlineto{\pgfqpoint{-0.048611in}{0.000000in}}%
\pgfusepath{stroke,fill}%
}%
\begin{pgfscope}%
\pgfsys@transformshift{1.002897in}{0.515123in}%
\pgfsys@useobject{currentmarker}{}%
\end{pgfscope}%
\end{pgfscope}%
\begin{pgfscope}%
\definecolor{textcolor}{rgb}{0.000000,0.000000,0.000000}%
\pgfsetstrokecolor{textcolor}%
\pgfsetfillcolor{textcolor}%
\pgftext[x=0.697341in, y=0.466898in, left, base]{\color{textcolor}{\rmfamily\fontsize{10.000000}{12.000000}\selectfont\catcode`\^=\active\def^{\ifmmode\sp\else\^{}\fi}\catcode`\%=\active\def
\end{pgfscope}%
\begin{pgfscope}%
\pgfsetbuttcap%
\pgfsetroundjoin%
\definecolor{currentfill}{rgb}{0.000000,0.000000,0.000000}%
\pgfsetfillcolor{currentfill}%
\pgfsetlinewidth{0.803000pt}%
\definecolor{currentstroke}{rgb}{0.000000,0.000000,0.000000}%
\pgfsetstrokecolor{currentstroke}%
\pgfsetdash{}{0pt}%
\pgfsys@defobject{currentmarker}{\pgfqpoint{-0.048611in}{0.000000in}}{\pgfqpoint{-0.000000in}{0.000000in}}{%
\pgfpathmoveto{\pgfqpoint{-0.000000in}{0.000000in}}%
\pgfpathlineto{\pgfqpoint{-0.048611in}{0.000000in}}%
\pgfusepath{stroke,fill}%
}%
\begin{pgfscope}%
\pgfsys@transformshift{1.002897in}{1.056790in}%
\pgfsys@useobject{currentmarker}{}%
\end{pgfscope}%
\end{pgfscope}%
\begin{pgfscope}%
\definecolor{textcolor}{rgb}{0.000000,0.000000,0.000000}%
\pgfsetstrokecolor{textcolor}%
\pgfsetfillcolor{textcolor}%
\pgftext[x=0.697341in, y=1.008565in, left, base]{\color{textcolor}{\rmfamily\fontsize{10.000000}{12.000000}\selectfont\catcode`\^=\active\def^{\ifmmode\sp\else\^{}\fi}\catcode`\%=\active\def
\end{pgfscope}%
\begin{pgfscope}%
\pgfsetbuttcap%
\pgfsetroundjoin%
\definecolor{currentfill}{rgb}{0.000000,0.000000,0.000000}%
\pgfsetfillcolor{currentfill}%
\pgfsetlinewidth{0.803000pt}%
\definecolor{currentstroke}{rgb}{0.000000,0.000000,0.000000}%
\pgfsetstrokecolor{currentstroke}%
\pgfsetdash{}{0pt}%
\pgfsys@defobject{currentmarker}{\pgfqpoint{-0.048611in}{0.000000in}}{\pgfqpoint{-0.000000in}{0.000000in}}{%
\pgfpathmoveto{\pgfqpoint{-0.000000in}{0.000000in}}%
\pgfpathlineto{\pgfqpoint{-0.048611in}{0.000000in}}%
\pgfusepath{stroke,fill}%
}%
\begin{pgfscope}%
\pgfsys@transformshift{1.002897in}{1.598457in}%
\pgfsys@useobject{currentmarker}{}%
\end{pgfscope}%
\end{pgfscope}%
\begin{pgfscope}%
\definecolor{textcolor}{rgb}{0.000000,0.000000,0.000000}%
\pgfsetstrokecolor{textcolor}%
\pgfsetfillcolor{textcolor}%
\pgftext[x=0.697341in, y=1.550231in, left, base]{\color{textcolor}{\rmfamily\fontsize{10.000000}{12.000000}\selectfont\catcode`\^=\active\def^{\ifmmode\sp\else\^{}\fi}\catcode`\%=\active\def
\end{pgfscope}%
\begin{pgfscope}%
\pgfsetbuttcap%
\pgfsetroundjoin%
\definecolor{currentfill}{rgb}{0.000000,0.000000,0.000000}%
\pgfsetfillcolor{currentfill}%
\pgfsetlinewidth{0.803000pt}%
\definecolor{currentstroke}{rgb}{0.000000,0.000000,0.000000}%
\pgfsetstrokecolor{currentstroke}%
\pgfsetdash{}{0pt}%
\pgfsys@defobject{currentmarker}{\pgfqpoint{-0.048611in}{0.000000in}}{\pgfqpoint{-0.000000in}{0.000000in}}{%
\pgfpathmoveto{\pgfqpoint{-0.000000in}{0.000000in}}%
\pgfpathlineto{\pgfqpoint{-0.048611in}{0.000000in}}%
\pgfusepath{stroke,fill}%
}%
\begin{pgfscope}%
\pgfsys@transformshift{1.002897in}{2.140123in}%
\pgfsys@useobject{currentmarker}{}%
\end{pgfscope}%
\end{pgfscope}%
\begin{pgfscope}%
\definecolor{textcolor}{rgb}{0.000000,0.000000,0.000000}%
\pgfsetstrokecolor{textcolor}%
\pgfsetfillcolor{textcolor}%
\pgftext[x=0.697341in, y=2.091898in, left, base]{\color{textcolor}{\rmfamily\fontsize{10.000000}{12.000000}\selectfont\catcode`\^=\active\def^{\ifmmode\sp\else\^{}\fi}\catcode`\%=\active\def
\end{pgfscope}%
\begin{pgfscope}%
\definecolor{textcolor}{rgb}{0.000000,0.000000,0.000000}%
\pgfsetstrokecolor{textcolor}%
\pgfsetfillcolor{textcolor}%
\pgftext[x=0.419563in,y=1.327623in,,]{\color{textcolor}{\rmfamily\fontsize{10.000000}{12.000000}\selectfont\catcode`\^=\active\def^{\ifmmode\sp\else\^{}\fi}\catcode`\%=\active\def
\end{pgfscope}%
\begin{pgfscope}%
\pgfsetrectcap%
\pgfsetmiterjoin%
\pgfsetlinewidth{0.803000pt}%
\definecolor{currentstroke}{rgb}{0.000000,0.000000,0.000000}%
\pgfsetstrokecolor{currentstroke}%
\pgfsetdash{}{0pt}%
\pgfpathmoveto{\pgfqpoint{1.002897in}{0.515123in}}%
\pgfpathlineto{\pgfqpoint{1.002897in}{2.140123in}}%
\pgfusepath{stroke}%
\end{pgfscope}%
\begin{pgfscope}%
\pgfsetrectcap%
\pgfsetmiterjoin%
\pgfsetlinewidth{0.803000pt}%
\definecolor{currentstroke}{rgb}{0.000000,0.000000,0.000000}%
\pgfsetstrokecolor{currentstroke}%
\pgfsetdash{}{0pt}%
\pgfpathmoveto{\pgfqpoint{5.336231in}{0.515123in}}%
\pgfpathlineto{\pgfqpoint{5.336231in}{2.140123in}}%
\pgfusepath{stroke}%
\end{pgfscope}%
\begin{pgfscope}%
\pgfsetrectcap%
\pgfsetmiterjoin%
\pgfsetlinewidth{0.803000pt}%
\definecolor{currentstroke}{rgb}{0.000000,0.000000,0.000000}%
\pgfsetstrokecolor{currentstroke}%
\pgfsetdash{}{0pt}%
\pgfpathmoveto{\pgfqpoint{1.002897in}{0.515123in}}%
\pgfpathlineto{\pgfqpoint{5.336231in}{0.515123in}}%
\pgfusepath{stroke}%
\end{pgfscope}%
\begin{pgfscope}%
\pgfsetrectcap%
\pgfsetmiterjoin%
\pgfsetlinewidth{0.803000pt}%
\definecolor{currentstroke}{rgb}{0.000000,0.000000,0.000000}%
\pgfsetstrokecolor{currentstroke}%
\pgfsetdash{}{0pt}%
\pgfpathmoveto{\pgfqpoint{1.002897in}{2.140123in}}%
\pgfpathlineto{\pgfqpoint{5.336231in}{2.140123in}}%
\pgfusepath{stroke}%
\end{pgfscope}%
\begin{pgfscope}%
\pgfsetbuttcap%
\pgfsetmiterjoin%
\definecolor{currentfill}{rgb}{1.000000,1.000000,1.000000}%
\pgfsetfillcolor{currentfill}%
\pgfsetlinewidth{0.000000pt}%
\definecolor{currentstroke}{rgb}{0.000000,0.000000,0.000000}%
\pgfsetstrokecolor{currentstroke}%
\pgfsetstrokeopacity{0.000000}%
\pgfsetdash{}{0pt}%
\pgfpathmoveto{\pgfqpoint{5.436231in}{0.515123in}}%
\pgfpathlineto{\pgfqpoint{5.652897in}{0.515123in}}%
\pgfpathlineto{\pgfqpoint{5.652897in}{2.140123in}}%
\pgfpathlineto{\pgfqpoint{5.436231in}{2.140123in}}%
\pgfpathlineto{\pgfqpoint{5.436231in}{0.515123in}}%
\pgfpathclose%
\pgfusepath{fill}%
\end{pgfscope}%
\begin{pgfscope}%
\pgfsys@transformshift{5.436667in}{0.518349in}%
\pgftext[left,bottom]{\includegraphics[interpolate=true,width=0.216667in,height=1.623333in]{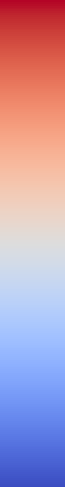}}%
\end{pgfscope}%
\begin{pgfscope}%
\pgfsetbuttcap%
\pgfsetroundjoin%
\definecolor{currentfill}{rgb}{0.000000,0.000000,0.000000}%
\pgfsetfillcolor{currentfill}%
\pgfsetlinewidth{0.803000pt}%
\definecolor{currentstroke}{rgb}{0.000000,0.000000,0.000000}%
\pgfsetstrokecolor{currentstroke}%
\pgfsetdash{}{0pt}%
\pgfsys@defobject{currentmarker}{\pgfqpoint{0.000000in}{0.000000in}}{\pgfqpoint{0.048611in}{0.000000in}}{%
\pgfpathmoveto{\pgfqpoint{0.000000in}{0.000000in}}%
\pgfpathlineto{\pgfqpoint{0.048611in}{0.000000in}}%
\pgfusepath{stroke,fill}%
}%
\begin{pgfscope}%
\pgfsys@transformshift{5.652897in}{0.515123in}%
\pgfsys@useobject{currentmarker}{}%
\end{pgfscope}%
\end{pgfscope}%
\begin{pgfscope}%
\definecolor{textcolor}{rgb}{0.000000,0.000000,0.000000}%
\pgfsetstrokecolor{textcolor}%
\pgfsetfillcolor{textcolor}%
\pgftext[x=5.750120in, y=0.466898in, left, base]{\color{textcolor}{\rmfamily\fontsize{10.000000}{12.000000}\selectfont\catcode`\^=\active\def^{\ifmmode\sp\else\^{}\fi}\catcode`\%=\active\def
\end{pgfscope}%
\begin{pgfscope}%
\pgfsetbuttcap%
\pgfsetroundjoin%
\definecolor{currentfill}{rgb}{0.000000,0.000000,0.000000}%
\pgfsetfillcolor{currentfill}%
\pgfsetlinewidth{0.803000pt}%
\definecolor{currentstroke}{rgb}{0.000000,0.000000,0.000000}%
\pgfsetstrokecolor{currentstroke}%
\pgfsetdash{}{0pt}%
\pgfsys@defobject{currentmarker}{\pgfqpoint{0.000000in}{0.000000in}}{\pgfqpoint{0.048611in}{0.000000in}}{%
\pgfpathmoveto{\pgfqpoint{0.000000in}{0.000000in}}%
\pgfpathlineto{\pgfqpoint{0.048611in}{0.000000in}}%
\pgfusepath{stroke,fill}%
}%
\begin{pgfscope}%
\pgfsys@transformshift{5.652897in}{0.961924in}%
\pgfsys@useobject{currentmarker}{}%
\end{pgfscope}%
\end{pgfscope}%
\begin{pgfscope}%
\definecolor{textcolor}{rgb}{0.000000,0.000000,0.000000}%
\pgfsetstrokecolor{textcolor}%
\pgfsetfillcolor{textcolor}%
\pgftext[x=5.750120in, y=0.913699in, left, base]{\color{textcolor}{\rmfamily\fontsize{10.000000}{12.000000}\selectfont\catcode`\^=\active\def^{\ifmmode\sp\else\^{}\fi}\catcode`\%=\active\def
\end{pgfscope}%
\begin{pgfscope}%
\pgfsetbuttcap%
\pgfsetroundjoin%
\definecolor{currentfill}{rgb}{0.000000,0.000000,0.000000}%
\pgfsetfillcolor{currentfill}%
\pgfsetlinewidth{0.803000pt}%
\definecolor{currentstroke}{rgb}{0.000000,0.000000,0.000000}%
\pgfsetstrokecolor{currentstroke}%
\pgfsetdash{}{0pt}%
\pgfsys@defobject{currentmarker}{\pgfqpoint{0.000000in}{0.000000in}}{\pgfqpoint{0.048611in}{0.000000in}}{%
\pgfpathmoveto{\pgfqpoint{0.000000in}{0.000000in}}%
\pgfpathlineto{\pgfqpoint{0.048611in}{0.000000in}}%
\pgfusepath{stroke,fill}%
}%
\begin{pgfscope}%
\pgfsys@transformshift{5.652897in}{1.408725in}%
\pgfsys@useobject{currentmarker}{}%
\end{pgfscope}%
\end{pgfscope}%
\begin{pgfscope}%
\definecolor{textcolor}{rgb}{0.000000,0.000000,0.000000}%
\pgfsetstrokecolor{textcolor}%
\pgfsetfillcolor{textcolor}%
\pgftext[x=5.750120in, y=1.360499in, left, base]{\color{textcolor}{\rmfamily\fontsize{10.000000}{12.000000}\selectfont\catcode`\^=\active\def^{\ifmmode\sp\else\^{}\fi}\catcode`\%=\active\def
\end{pgfscope}%
\begin{pgfscope}%
\pgfsetbuttcap%
\pgfsetroundjoin%
\definecolor{currentfill}{rgb}{0.000000,0.000000,0.000000}%
\pgfsetfillcolor{currentfill}%
\pgfsetlinewidth{0.803000pt}%
\definecolor{currentstroke}{rgb}{0.000000,0.000000,0.000000}%
\pgfsetstrokecolor{currentstroke}%
\pgfsetdash{}{0pt}%
\pgfsys@defobject{currentmarker}{\pgfqpoint{0.000000in}{0.000000in}}{\pgfqpoint{0.048611in}{0.000000in}}{%
\pgfpathmoveto{\pgfqpoint{0.000000in}{0.000000in}}%
\pgfpathlineto{\pgfqpoint{0.048611in}{0.000000in}}%
\pgfusepath{stroke,fill}%
}%
\begin{pgfscope}%
\pgfsys@transformshift{5.652897in}{1.855525in}%
\pgfsys@useobject{currentmarker}{}%
\end{pgfscope}%
\end{pgfscope}%
\begin{pgfscope}%
\definecolor{textcolor}{rgb}{0.000000,0.000000,0.000000}%
\pgfsetstrokecolor{textcolor}%
\pgfsetfillcolor{textcolor}%
\pgftext[x=5.750120in, y=1.807300in, left, base]{\color{textcolor}{\rmfamily\fontsize{10.000000}{12.000000}\selectfont\catcode`\^=\active\def^{\ifmmode\sp\else\^{}\fi}\catcode`\%=\active\def
\end{pgfscope}%
\begin{pgfscope}%
\definecolor{textcolor}{rgb}{0.000000,0.000000,0.000000}%
\pgfsetstrokecolor{textcolor}%
\pgfsetfillcolor{textcolor}%
\pgftext[x=6.444565in,y=1.327623in,,]{\color{textcolor}{\rmfamily\fontsize{10.000000}{12.000000}\selectfont\catcode`\^=\active\def^{\ifmmode\sp\else\^{}\fi}\catcode`\%=\active\def
\end{pgfscope}%
\begin{pgfscope}%
\pgfsetrectcap%
\pgfsetmiterjoin%
\pgfsetlinewidth{0.803000pt}%
\definecolor{currentstroke}{rgb}{0.000000,0.000000,0.000000}%
\pgfsetstrokecolor{currentstroke}%
\pgfsetdash{}{0pt}%
\pgfpathmoveto{\pgfqpoint{5.436231in}{0.515123in}}%
\pgfpathlineto{\pgfqpoint{5.544564in}{0.515123in}}%
\pgfpathlineto{\pgfqpoint{5.652897in}{0.515123in}}%
\pgfpathlineto{\pgfqpoint{5.652897in}{2.140123in}}%
\pgfpathlineto{\pgfqpoint{5.544564in}{2.140123in}}%
\pgfpathlineto{\pgfqpoint{5.436231in}{2.140123in}}%
\pgfpathlineto{\pgfqpoint{5.436231in}{0.515123in}}%
\pgfpathclose%
\pgfusepath{stroke}%
\end{pgfscope}%
\end{pgfpicture}%
\makeatother%
\endgroup%

%% file: conclusion.tex
\section{Conclusion}
\label{sec:conclusion}

\noindent
We formulated tipping points in energy system design as an
optimistic bilevel optimization problem that identifies the smallest
cost changes admitting a desired optimal design. For linear followers,
we established attainment for feasible instances under weak assumptions
and identified a tractable special case. For generalized flow models,
we derived variable bounds and cycle constraints to strengthen the
single-level reformulations of the respective bilevel problem.

The power-to-heat case study illustrates how investment-cost changes
can make a boiler-free design optimal. Moreover, our computational
results show that the choice of reformulation depends strongly on
which costs may change. Strong duality performs well when only
investment costs vary, whereas combining it with complementarity is
particularly effective when operational costs may also vary.


%% file: comp_results_backup.tex
\section{Computational Results without Objective Initialization}
\label{apx:origresults}

\begin{table}
    \centering
    \rotatebox{270}{%
        \begin{minipage}{0.95\textheight}
            \centering
            \caption{Numerical results on randomly generated instances without cutoff initialization, using $C_1$, $D$ as defined in \eqref{follower:flowswitches}, and $p = 1$.}
            \setlength{\tabcolsep}{3.8pt} 
            \begin{tabular}{@{}lrrrrrrrrrrrr@{}}
                \toprule
                & \multicolumn{3}{c}{\eqref{opt:bilevel:KKT}} &
                \multicolumn{3}{c}{\eqref{opt:bilevel:SD}} &
                \multicolumn{3}{c}{(TP-KKT-SD)} &
                \multicolumn{3}{c}{\eqref{opt:bilevel:value}} \\
                \cmidrule(lr){2-4}\cmidrule(lr){5-7}\cmidrule(lr){8-10}\cmidrule(l){11-13}
                Class & \#sol. & \#nodes & time (s) & \#sol. & \#nodes & time (s) & \#sol. & \#nodes & time (s) & \#sol. & \#nodes & time (s) \\
                \midrule
                10\_20\_5    &       10 &    864.3 &     1.15 &       10 &   2951.7 &     3.74 &       10 &    265.9 &     0.55 &        9 &    799.4 &   721.37 \\
                10\_20\_10   &       10 &    684.1 &     0.60 &       10 &   5070.3 &     7.29 &       10 &    421.8 &     0.58 &        6 &   2728.1 &  2882.41 \\
                10\_30\_5    &       10 &  30698.7 &    13.26 &       10 &   4984.4 &     6.88 &       10 &   1732.1 &     1.97 &        9 &   1457.9 &   722.51 \\
                10\_30\_10   &       10 &  84957.1 &    49.27 &       10 &   9484.5 &    11.14 &       10 &   5091.4 &     4.22 &        6 &   7289.8 &  2885.30 \\
                10\_50\_5    &        9 &  2078209.6 &  1404.48 &       10 &   2191.5 &     5.56 &       10 &  11121.6 &     9.84 &        8 &   2472.0 &  1442.61 \\
                10\_50\_10   &        4 &  11772861.2 &  5272.46 &        9 &  449442.7 &   812.69 &        9 &  178923.6 &   843.61 &        5 &  11176.5 &  3608.26 \\
                20\_30\_5    &       10 &   6601.0 &     4.70 &        9 &  927819.6 &   764.18 &       10 &   5023.9 &     4.32 &        8 &  53038.6 &  1448.64 \\
                20\_30\_10   &       10 &   8842.8 &     5.54 &        9 &  1705694.1 &  2159.09 &       10 &   3028.0 &     3.51 &        4 &  116305.3 &  4326.47 \\
                20\_50\_5    &        6 &  1642354.2 &  3711.99 &       10 &  347615.7 &   417.25 &        8 &  2487954.6 &  1474.41 &        8 &  10030.3 &  1451.52 \\
                20\_50\_10   &        2 &  14048623.2 &  6514.46 &        6 &  2944477.1 &  4451.79 &        5 &  5819641.0 &  3763.53 &        6 &  399495.5 &  2938.76 \\
                20\_100\_5   &        5 &  11068123.5 &  4658.52 &       10 &  60332.0 &    74.42 &        4 &  24219390.9 &  4686.19 &        8 &  18612.9 &  1451.45 \\
                20\_100\_10  &        1 &  24235769.1 &  6495.46 &       10 &  471835.3 &   580.83 &        2 &  23480309.7 &  5975.04 &        4 &  374770.2 &  4348.17 \\
                \midrule
                Average    &      7.2 &  5414882.4 &  2344.32 &      9.4 &  577658.2 &   774.57 &      8.2 &  4684408.7 &  1397.31 &      6.8 &  83181.4 &  2352.29 \\
                \bottomrule
            \end{tabular}
        \end{minipage}
    }
\end{table}

\begin{table}
    \centering
    \rotatebox{270}{%
        \begin{minipage}{0.95\textheight}
            \centering
            \caption{Numerical results on randomly generated instances without cutoff initialization, using $C_2$, $D$ as defined in \eqref{follower:flowswitches}, and $p = 1$.}
            \setlength{\tabcolsep}{3.8pt} 
            \begin{tabular}{@{}lrrrrrrrrrrrr@{}}
                \toprule
                & \multicolumn{3}{c}{\eqref{opt:bilevel:KKT}} &
                \multicolumn{3}{c}{\eqref{opt:bilevel:SD}} &
                \multicolumn{3}{c}{(TP-KKT-SD)} &
                \multicolumn{3}{c}{\eqref{opt:bilevel:value}} \\
                \cmidrule(lr){2-4}\cmidrule(lr){5-7}\cmidrule(lr){8-10}\cmidrule(l){11-13}
                Class & \#sol. & \#nodes & time (s) & \#sol. & \#nodes & time (s) & \#sol. & \#nodes & time (s) & \#sol. & \#nodes & time (s) \\
                \midrule
                10\_20\_5    &       10 &   1497.1 &     1.55 &        2 &  5780886.2 &  5991.66 &       10 &   4047.4 &     3.95 &        0 &  49570.1 &  7200.00 \\
                10\_20\_10   &       10 &   1177.1 &     1.35 &        0 &  4175825.9 &  7200.00 &       10 &   1606.7 &     2.10 &        0 &  138964.1 &  7200.06 \\
                10\_30\_5    &        9 &  555347.5 &   746.24 &        1 &  5991993.0 &  6486.13 &        9 &  340696.6 &   770.84 &        0 &  220647.2 &  7201.46 \\
                10\_30\_10   &        9 &  492031.6 &   731.51 &        1 &  5744279.0 &  6533.07 &       10 &  387301.4 &   617.49 &        1 &  177070.1 &  6503.93 \\
                10\_50\_5    &        2 &  7452433.1 &  6469.00 &        0 &  7276128.8 &  7200.03 &        7 &  9622234.0 &  3811.62 &        0 &  1197167.2 &  7200.00 \\
                10\_50\_10   &        1 &  10009013.2 &  6690.53 &        3 &  4224125.0 &  5066.11 &        5 &  7380165.7 &  3620.11 &        0 &  928710.3 &  7200.01 \\
                20\_30\_5    &       10 &  10930.4 &     9.35 &        0 &  5673086.5 &  7200.03 &       10 &   8036.2 &     9.65 &        0 &  79307.0 &  7201.11 \\
                20\_30\_10   &       10 &  19151.1 &    14.72 &        0 &  5934071.4 &  7200.03 &       10 &  11879.3 &    14.73 &        0 &  150316.6 &  7201.56 \\
                20\_50\_5    &        5 &  10743943.0 &  4403.80 &        0 &  6065102.9 &  7200.03 &        5 &  12384640.2 &  3655.30 &        0 &  1147385.6 &  7200.19 \\
                20\_50\_10   &        1 &  19919921.4 &  7106.22 &        0 &  5545268.7 &  7200.03 &        1 &  25113836.2 &  6484.16 &        0 &  705158.4 &  7200.01 \\
                20\_100\_5   &        0 &  14152953.8 &  7200.85 &        0 &  4142817.4 &  7200.02 &        1 &  10578361.8 &  6557.27 &        0 &  815772.5 &  7200.01 \\
                20\_100\_10  &        0 &  21348285.1 &  7201.04 &        0 &  4190082.6 &  7200.02 &        0 &  23721649.0 &  7204.34 &        0 &  1378573.0 &  7200.25 \\
                \midrule
                Average    &      5.6 &  7058890.4 &  3381.35 &      0.6 &  5395305.6 &  6806.43 &      6.5 &  7462871.2 &  2729.30 &      0.1 &  582386.8 &  7142.38 \\
                \bottomrule
            \end{tabular}
            \end{minipage}
        }
    \end{table}

\begin{figure}[htbp]
    \centering
    \ref{perforiglegend}

    \medskip
    \begin{subfigure}[t]{0.49\textwidth}
        \centering
        \begin{tikzpicture}
            \begin{axis}[
                width=.98\linewidth, 
                height=6cm,
                xlabel={Solving time (seconds)},
                ylabel={Fraction of instances solved},
                xmin=0.1,
                xmax=\timelimit,
                ymin=0,
                ymax=1,
                xmode=log,
                log ticks with fixed point={1000 sep={}},
                xtick={0.1, 1, 10, 100, 1000, 7200},
                ytick={0,0.1,...,1},
                grid=major,
                legend to name=perforiglegend,
                legend columns=4,
                legend style={/tikz/every even column/.append style={column sep=1em}},
                legend cell align=left,
                thick,
                cycle list name=mycolors,
                ]
                \addcumulativeplot{bilevel_kkt_sos1}{\eqref{opt:bilevel:KKT}}{\alldesignorigtable}
                \addcumulativeplot{bilevel_sd_nlp}{\eqref{opt:bilevel:SD}}{\alldesignorigtable}
                \addcumulativeplot{bilevel_kkt_sd}{(TP-KKT-SD)}{\alldesignorigtable}
                \addcumulativeplot{bilevel_value}{\eqref{opt:bilevel:value}}{\alldesignorigtable}
            \end{axis}
        \end{tikzpicture}
        \caption{Leader set $C_1$.}
    \end{subfigure}%
    \hfill
    \begin{subfigure}[t]{0.49\textwidth}
        \centering
        \begin{tikzpicture}
            \begin{axis}[
                width=.98\linewidth, 
                height=6cm,
                xlabel={Solving time (seconds)},
                xmin=0.1,
                xmax=\timelimit,
                ymin=0,
                ymax=1,
                xmode=log,
                log ticks with fixed point={1000 sep={}},
                xtick={0.1, 1, 10, 100, 1000, 7200},
                ytick={0,0.1,...,1},
                yticklabels={},
                grid=major,
                legend to name=perforiglegenddummy,
                thick,
                cycle list name=mycolors,
                ]
                \addcumulativeplot{bilevel_kkt_sos1}{\eqref{opt:bilevel:KKT}}{\allcostorigtable}
                \addcumulativeplot{bilevel_sd_nlp}{\eqref{opt:bilevel:SD}}{\allcostorigtable}
                \addcumulativeplot{bilevel_kkt_sd}{(TP-KKT-SD)}{\allcostorigtable}
                \addcumulativeplot{bilevel_value}{\eqref{opt:bilevel:value}}{\allcostorigtable}
            \end{axis}
        \end{tikzpicture}
        \caption{Leader set $C_2$.}
    \end{subfigure}
    \caption{Performance diagrams on randomly generated instances without cutoff initialization, with $D$
        as defined in~\eqref{follower:flowswitches} and $p = 1$; the horizontal axis is logarithmic.}
\end{figure}
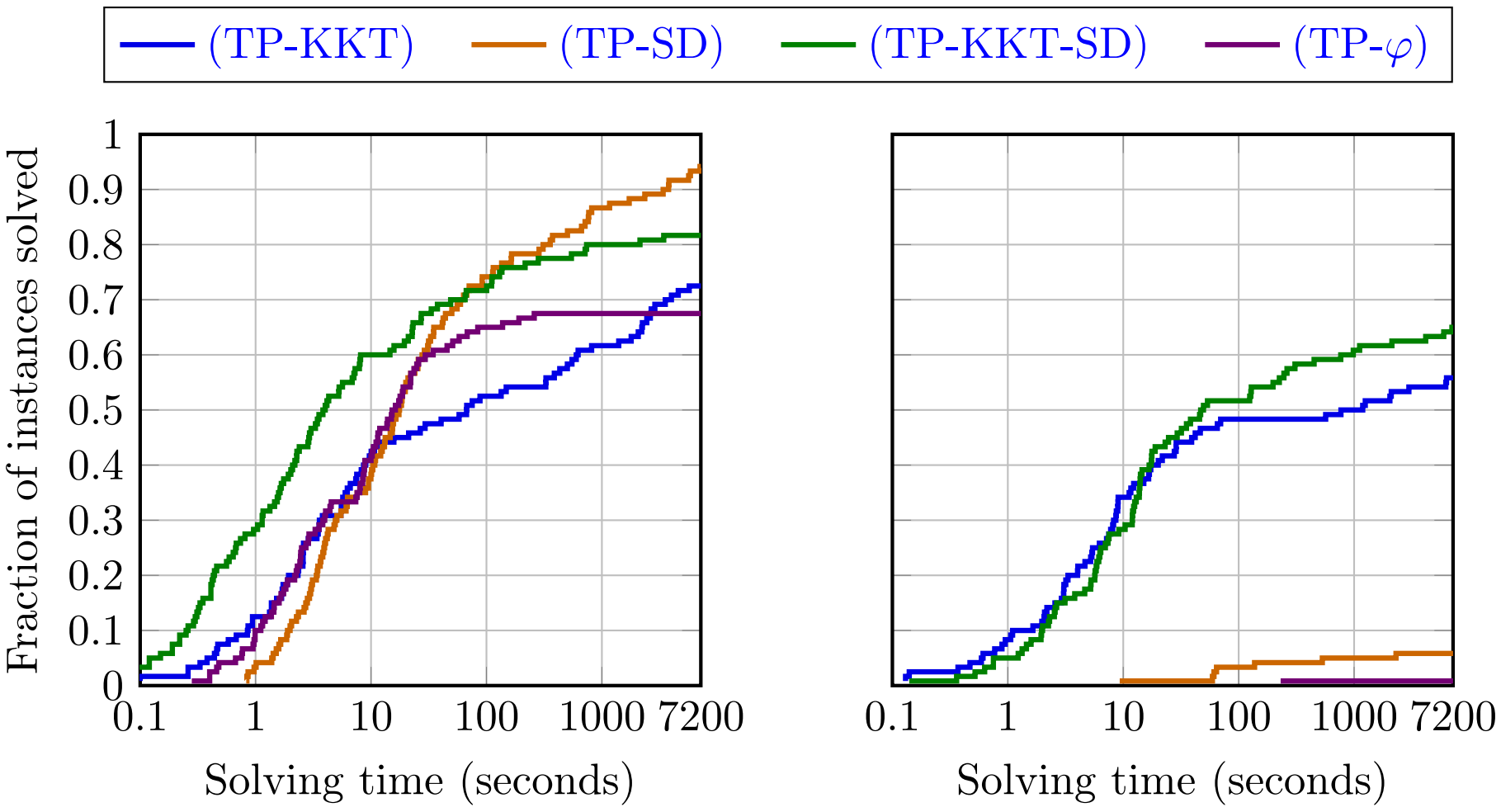